\documentclass[11pt,reqno]{amsart}
\usepackage[T1]{fontenc}
\usepackage{lmodern}

\usepackage{amsmath, amsthm, amssymb, mathtools}
\usepackage{amsfonts}
\usepackage{bm}
\usepackage{pifont}
\usepackage{enumitem}
\usepackage{graphicx}
\usepackage{subcaption}

\usepackage[
  colorlinks=false,
  pdfborder={0 0 1},
  linkbordercolor={1 0 0},
  citebordercolor={0 1 0},
  linktoc=section
]{hyperref}

\usepackage[english]{babel}
\usepackage{mathrsfs}

\usepackage{thmtools}
\theoremstyle{plain}
\declaretheorem[title=Theorem, parent=section]{theorem}
\declaretheorem[title=Lemma,sibling=theorem]{lemma}
\declaretheorem[title=Proposition,sibling=theorem]{proposition}

\declaretheorem[title=Remark, parent=section]{remark}
\declaretheorem[title=Definition,parent=section]{definition}

\theoremstyle{definition}

\declaretheorem[title=Assumption, numbered=no]{assumption*}

\numberwithin{equation}{section}

\usepackage{dsfont}
\usepackage{bbm}

\newcommand{\R}{\mathbb{R}}

\newcommand{\average}{{\mathchoice {\kern1ex\vcenter{\hrule height.4pt
width 6pt depth0pt} \kern-9.7pt} {\kern1ex\vcenter{\hrule
height.4pt width 4.3pt depth0pt} \kern-7pt} {} {} }}

\newcommand{\norm}[2]{\left\|#1\right\|_{#2}}
\DeclareMathOperator*{\essliminf}{ess\,lim\,inf}
\DeclareMathOperator*{\esslimsup}{ess\,lim\,sup}
\DeclareMathOperator{\tr}{tr}
\makeatletter
\@ifundefined{subjclassname@2020}{\@namedef{subjclassname@2020}{\textup{2020} Mathematics Subject Classification}}{}
\makeatother
\hypersetup{pdftitle={Gradient regularity for degenerate or singular fully nonlinear elliptic equations with measurable data}}

\begin{document}
\allowdisplaybreaks
\title[Sharp gradient estimates and pointwise Schauder-type estimates]{Sharp gradient estimates and pointwise Schauder-type estimates for degenerate or singular fully nonlinear elliptic equations with $L^q$ data}
\author{Jiangwen Wang}
\author{Yunwen Yin}
\author{Zhannan Zhuang}

\address{School of Mathematics of Southeast University, Southeast University, Nanjing 211189, P.R. China}
\email{\url{jiangwen\_wang@seu.edu.cn}}
\email{\url{yunwenyin@seu.edu.cn}}

\address{Department of Mathematics, Southern University of Science and Technology, Shenzhen, China}
\email{\url{zhuangzn2022@mail.sustech.edu.cn}}

\date{\today}
	\thanks{\(\dagger\)These authors contributed equally and are listed in alphabetical order}


\begin{abstract}
In this paper, we study bounded viscosity solutions of
\[
  \Phi(x,|Du|)F(D^2u)=f(x) \quad\text{in } B_1,
\]
where $F$ is uniformly elliptic, $\Phi$ has growth indices
$-1<\gamma\le\mu$, and $f\in L^q(B_1)$ with $q>n$. By means of a geometric approach, we establish optimal interior $C^{1,\alpha}$ regularity for a broad class of degenerate or singular fully nonlinear elliptic equations. In the degenerate regime, we show that power decay of the local $L^q$ norm of the source yields improved pointwise $ C^{1,\beta}$ regularity. Moreover, we also show that the Hessian vanishes at any local extremum where the source decays sufficiently fast. It is worth noting that these regularity results are sharp with respect to the
data, and appear to be the first of this generality for measurable $L^q$-sources.
\end{abstract}

\maketitle
\tableofcontents

\section{Introduction}\label{sec:intro}
In this paper, we study regularity properties of bounded viscosity solutions for a class of degenerate or singular fully nonlinear elliptic equations
\begin{equation}\label{eq:main}
 \Phi(x,|Du|)F(D^2u)= f(x)
 \quad\text{in } B_1\subset\R^n.
\end{equation}
Here $n\ge2 $ and $ f\in L^q(B_1) $ for some $ q>n $. \( F : \mathrm{Sym}(n) \times \Omega \to \mathbb{R} \) is a uniformly \((\lambda, \Lambda)\)-elliptic operator in the sense of \hyperref[A1]{\bf (A1)}. \( \Phi : B_{1} \times (0, \infty) \to (0, \infty) \) is a continuous map whose gradient degeneracy and singularity are described in \hyperref[A2]{\bf (A2)}--\hyperref[A3]{\bf (A3)}.

The classical model of coefficient in \eqref{eq:main} is
$\Phi(x,t)=t^\kappa$, with $\kappa>-1$. The equation then
degenerates as $|Du|\to0$ when $\kappa>0$ and becomes singular
when $-1<\kappa<0$. Birindelli and Demengel established comparison
principles for singular operators and proved solvability of the
Dirichlet problem under suitable structural and boundary assumptions
\cite{BDcomparison,BDdirichlet}. For the degenerate power model,
Imbert and Silvestre proved interior $C^{1,\alpha}$ estimates
\cite{IS}, and Ara\'ujo-Ricarte-Teixeira identified the optimal gradient H\"older regularity in \cite{ART}. Beyond power laws, Bronzi et al.~\cite{BPRT} studied variable
exponents, and Baasandorj et al.~\cite{BBLL} proved interior
gradient H\"older estimates for general degenerate or singular regimes with bounded continuous data $ f $; see \cite{De21, AS26, FRZ21, De22, BKO25} for more related regularity results. For boundary estimates and equations with lower-order terms, see \cite{WJ26c,WJ26d,WJ26b}. For nonlocal and parabolic counterparts, see \cite{WJ26a,WdJ25,WZJ26,W26}.

For the normalized $p$-Poisson equation, Attouchi-Parviainen-Ruosteenoja in \cite{APR} established interior $C^{1,\alpha}$ estimates. Later, Attouchi-Ruosteenoja in \cite{AR} extended this result to the degenerate or singular equations
\begin{equation}\label{}
  -|Du|^\kappa\Delta_p^{\mathrm N}u=f   \quad   \text{in } B_1
\end{equation}
for $\kappa>-1$. In a very recent work \cite{WYJ25}, the present authors, together with Jiang, established local gradient H\"older estimates for degenerate equations with general variable exponents. while Alcantara-Santos-Urbano \cite{ASU} obtained
such estimates for general weights $ \Phi(x,|Du|) $, covering both degenerate and singular equations.

\vspace{2mm}

A further question is how the integrability of the source affects
gradient regularity. More recently, Pimentel, Santos and
Teixeira \cite{PST} studied
\begin{equation}\label{}
  |Du|^\kappa F(D^2u)=f  \quad   \text{in } B_{1},
\end{equation}
where $\kappa\ge0$ and $F$ is uniformly elliptic. For $f\in C(B_1)\cap L^q(B_1)$ with $q>n$, they proved interior optimal
$C^{1,\alpha}$ estimates for every
\[
 0<\alpha<\min\left\{\alpha_0^-,
              \frac{1-\frac{n}{q}}{1+\kappa}\right\},
\]
where $\alpha_0^-$ is any fixed exponent below the gradient
H\"older exponent for the homogeneous equation $F(D^2u)=0$.
Their estimates depend on $f$ only through its $L^q$ norm. Simultaneously, Kim and Lee \cite{KL} also obtained the same estimate.
For the weighted normalized $p$-Laplacian,
\begin{equation*}
 -\Phi(x,|Du|)\Delta_p^{\mathrm N}u=f
 \quad\text{in }B_1,
\end{equation*}
Wang and Yin
\cite{WY26} recently treated merely measurable $f\in L^q(B_1)$,
$q>n$, proving interior $C^{1,\alpha}$ estimates for $L^q$-viscosity
solutions in the general degenerate or singular regimes.

\vspace{2mm}

Motivated by \cite{AR, WYJ25, WY26, ASU, PST}, we establish sharp
interior gradient H\"older estimates for $L^q$-viscosity solutions
of \eqref{eq:main} with $f\in L^q(B_1)$, $q>n$. This covers degenerate, singular and mixed growth.

Before stating the main result, we list the assumptions required throughout the paper.

\noindent
\label{A1} {\bf (A1).} $F$ is uniformly elliptic with $F(\mathrm{O}_n) = 0$; namely, there exist constants $0 < \lambda \leq \Lambda$ such that, for all $\mathrm{M}, \mathrm{N} \in \mathrm{Sym}(n)$,
\[
  \mathscr{P}^{-}_{\lambda,\Lambda}(\mathrm{M}-\mathrm{N}) \leq F(\mathrm{M}) - F(\mathrm{N})
  \leq \mathscr{P}^{+}_{\lambda,\Lambda}(\mathrm{M}-\mathrm{N}),
\]
where $\mathscr{P}^{\pm}$ denote the \textit{Pucci extremal operators} \cite{CC95}, i.e.,
\[
  \mathscr{P}^{+}_{\lambda,\Lambda}(\mathrm{X})
  := \lambda \sum_{e_{i}<0} e_{i}(\mathrm{X}) + \Lambda \sum_{e_{i}>0} e_{i}(\mathrm{X}),
  \quad \text{and} \quad
  \mathscr{P}^{-}_{\lambda,\Lambda}(\mathrm{X})
  := \lambda \sum_{e_{i}>0} e_{i}(\mathrm{X}) + \Lambda \sum_{e_{i}<0} e_{i}(\mathrm{X}).
\]

For the degenerate term $ \Phi $, we assume that there are constants
$B,M\ge1$ and exponents $-1<\gamma\le\mu<\infty$ such that

\noindent
\label{A2} {\bf (A2).} $\frac{1}{B}\le\Phi(x,1)\le B$ for every $x\in B_1$.

\noindent
\label{A3} {\bf (A3).} For every $x\in B_1$ and $0<s\le t$,
\[
 \frac{\Phi(x,s)}{s^\gamma}\le M\frac{\Phi(x,t)}{t^\gamma},
 \qquad
 \frac{\Phi(x,t)}{t^\mu}\le M\frac{\Phi(x,s)}{s^\mu}.
\]
Thus $ t\mapsto\frac{\Phi(x,t)}{t^\gamma} $ is almost increasing and
$t\mapsto\frac{\Phi(x,t)}{t^\mu}$ is almost decreasing, uniformly
in $x$. Comparing $\Phi(x,t)$ with $\Phi(x,1)$ gives
\begin{equation}\label{eq:powerbounds}
\begin{aligned}
 \frac{t^\mu}{BM}   &\le\Phi(x,t)\le BMt^\gamma, &&  \text{if } \quad 0<t\le1,    \\
 \frac{t^\gamma}{BM} &\le\Phi(x,t)\le BMt^\mu,     && \text{if } \quad t\ge1.
\end{aligned}
\end{equation}

We recall that, as a consequence of the Krylov-Safonov theory \cite{CC95}, viscosity solutions to the homogeneous equation
\[
F(D^2 u) = 0 \quad \text{in } \Omega,
\]
with \( F \) uniformly \((\lambda, \Lambda)\)-elliptic, belong to \( C^{1,\alpha_{0}}_{\mathrm{loc}}(\Omega) \) for some constant \( \alpha_{0} \equiv \alpha_{0}(n, \lambda, \Lambda) \in (0, 1) \).

\subsection{Main results} Now we present the first main result of this paper.

\begin{theorem}[Interior $ C^{1,\alpha}$ regularity]
\label{thm:main}
Suppose that the assumptions \hyperref[A1]{\bf (A1)}--\hyperref[A3]{\bf (A3)} hold. Let
$u \in C(B_1)\cap L^\infty(B_1) $ be an $L^q$-viscosity solution of
\eqref{eq:main} with $f\in L^q(B_1)$ for some $ n < q < \infty $. Set
\begin{equation}\label{eq:alpharange}
 \alpha:=\min\left\{\alpha_0^-,
          \frac{1-\frac{n}{q}}{1+\max\{\mu,0\}}\right\}.
\end{equation}
Then $u\in C^{1,\alpha}(B_{\frac{1}{2}})$. Moreover, there exists a positive constant $ \mathrm{C} = \mathrm{C}(n,\lambda,\Lambda,q,\gamma,\mu,B,M, \alpha_{0}) $ such that
\begin{equation}\label{eq:mainestimate}
 \norm{u}{C^{1,\alpha}(B_{\frac{1}{2}})}
 \le \mathrm{C}\left(\norm{u}{L^\infty(B_1)}
       +\norm{f}{L^q(B_1)}^{\frac{1}{1+\gamma}}
       +\norm{f}{L^q(B_1)}^{\frac{1}{1+\mu}}\right),
\end{equation}
where $\alpha_0^{-}$ is any fixed exponent in $(0,\alpha_0) $.
\end{theorem}

Before proceeding further, we make the following important remarks.

\begin{remark}
The exponent in
Theorem~\ref{thm:main} takes the form
\[
\alpha=
\begin{cases}
\displaystyle
\min\left\{\alpha_0^-,\frac{1-\frac{n}{q}}{1+\mu}\right\},
& 0\le\gamma\le\mu,\\[8pt]
\displaystyle
\min\left\{\alpha_0^-,1-\frac{n}{q}\right\},
& -1<\gamma\le\mu<0,\\[8pt]
\displaystyle
\min\left\{\alpha_0^-,\frac{1-\frac{n}{q}}{1+\mu}\right\},
& -1<\gamma<0\le\mu.
\end{cases}
\]
In the mixed case, the lower index $\gamma$ enters the estimate
through the normalization of the source, while the upper index
$\mu$ determines the restriction on $\alpha$ imposed by the data.
In all three cases, the data endpoint is admissible whenever it
lies strictly below $\alpha_0$. The examples in
Section~\ref{sec:sharpness} show that this restriction is sharp
over the admissible class, already for $F(\mathrm{X})=\tr \mathrm{X}$.
\end{remark}

\begin{remark}\label{rem:convex}
If $F$ is convex or concave, the Evans--Krylov estimate
gives $ \alpha_{0} =1 $, so \eqref{eq:mainestimate} holds with
$ \alpha=\frac{1-\frac{n}{q}}{1+\max\{\mu,0\}} $.
\end{remark}

\begin{remark}\label{rem:examples}
Assumptions \hyperref[A2]{\bf (A2)}--\hyperref[A3]{\bf (A3)} include power, variable exponent, double phase and multiphase growth:
\[
 \begin{gathered}
  \Phi(x,t)=t^\kappa,
  \qquad
  \Phi(x,t)=t^{\kappa(x)},\\[3pt]
  \Phi(x,t)=t^\kappa+a(x)t^\sigma,
  \qquad
  \Phi(x,t)=t^{\kappa(x)}+a(x)t^{\sigma(x)},\\[3pt]
  \Phi(x,t)=t^\kappa+a(x)t^\sigma+b(x)t^\eta.
 \end{gathered}
\]
Here $a,b\in C(B_1)\cap L^\infty(B_1)$ are nonnegative,
all exponents lie in $[\gamma,\mu]$, and the variable
exponents are continuous.
The logarithmic coefficient
\[
 \Phi(x,t)=t^\kappa\bigl(1+\log(1+t)\bigr),
 \quad \kappa>-1,
\]
also satisfies these assumptions, with growth indices
$\gamma=\kappa$ and $\mu=\kappa+1$.
\end{remark}

Theorem~\ref{thm:main} gives an interior gradient estimate in terms
of $\norm{f}{L^q(B_1)}$. Now it is natural to ask whether if $\norm{f}{L^q(B_r(x_0))}$ decays
like $O(r^\theta)$ for some $\theta>0$ in the degenerate setting, can one improve the
H\"older exponent of $Du$ at $x_0$? Our next result answers this question in full. More precisely, assume that $0\le\gamma\le\mu$ and fix a ball $ B_R(x_0)\Subset B_1 $. In addition,

\noindent
\label{A4} {\bf (A4).} suppose that there exist constants $ K\ge0 $ and $ \theta\ge0 $ such that
\begin{equation*}
 \norm{f}{L^q(B_r(x_0))}\le K r^\theta
 \quad\text{for every }0<r\le R.
\end{equation*}

For a scalar function $v$ with Taylor polynomial $P_{x_0}^m v$ of degree $m$ at $x_0$, we write
\[
 [v]_{C^{m,\sigma}(x_0)}
 :=\sup_{0<|x-x_0|<\frac{R}{4}}
   \frac{|v(x)-P_{x_0}^m v(x)|}{|x-x_0|^{m+\sigma}},
 \quad P_{x_0}^0v:=v(x_0).
\]

We now state our second main result involving the improved pointwise $C^{1,\beta}$ regularity at $ x_0 $.

\begin{theorem}[Pointwise $C^{1,\beta}$ regularity]
\label{thm:extra12}
Suppose that \hyperref[A1]{\textbf{(A1)}}--\hyperref[A4]{\textbf{(A4)}}
hold with $0\le\gamma\le\mu$. Let
$u\in C^0(B_1)\cap L^\infty(B_1)$ be an $L^q$-viscosity solution of
\eqref{eq:main} with $f\in L^q(B_1)$ for some $n<q<\infty$. Set
\begin{equation}\label{eq:betarange}
 \beta:=\min\left\{
   \alpha_0^-,
   \frac{1+\theta-\frac{n}{q}}{1+\mu}
 \right\}.
\end{equation}
Then $u$ is pointwise $C^{1,\beta}$ at $x_0$. Moreover, there exists
a constant $\mathrm{C}=\mathrm{C}(n,\lambda,\Lambda,q,\gamma,\mu,B,M,\theta,\alpha_{0})>0$
such that
\begin{equation}\label{eq:center-tangent}
\begin{aligned}
 [u]_{C^{1,\beta}(x_0)}+[Du]_{C^{0,\beta}(x_0)} \le \frac{\mathrm{C}}{R^\beta}
 \left(
   \frac{\norm{u-u(x_0)}{L^\infty(B_R(x_0))}}{R}
   +K_R^{\frac{1}{1+\gamma}}
   +K_R^{\frac{1}{1+\mu}}
 \right),
\end{aligned}
\end{equation}
where $K_R:=K R^{1+\theta-\frac{n}{q}}$.
\end{theorem}

\begin{remark}
If $F$ is convex or concave and $ 0 \leq \theta < \mu + \frac{n}{q} $, then \eqref{eq:center-tangent} holds with $ \beta=\frac{1+\theta-\frac{n}{q}}{1+\mu} $.
\end{remark}

At a local extremum $x_0$, the gradient vanishes, so
Theorem~\ref{thm:extra12} estimates how rapidly $u(x)$ approaches
$u(x_0)$. If the $L^q$ norm of $f$ on balls centered at $x_0$
decays sufficiently fast, we can go one order further.
Our third main result shows that $D^2u(x_0)=0$ and gives a sharp
bound for $|u(x)-u(x_0)|$ in terms of the decay of the source.

\begin{theorem}[Pointwise $ C^{2,\epsilon}$ regularity at a local extremum]
\label{thm:extra13}
Under the hypotheses of Theorem~\ref{thm:extra12}. Assume in addition $ x_0$ is a local extrema for $ u $ and $\theta>\mu+\frac{n}{q}$.   Then $Du(x_0)=0$, and $Du$ is differentiable at $x_0$ with
$D^2u(x_0)=0$. Moreover, there exists a constant
$\mathrm{C}=\mathrm{C}(n,\lambda,\Lambda,q,\gamma,\mu,B,M,\theta)>0$ such that
\begin{equation}\label{eq:center-extreme}
\begin{aligned}
 [u]_{C^{2,\varepsilon}(x_0)}+[Du]_{C^{1,\varepsilon}(x_0)}
\le \frac{\mathrm{C}}{R^{1+\varepsilon}}
 \left(
   \frac{\norm{u-u(x_0)}{L^\infty(B_R(x_0))}}{R}
   +K_R^{\frac{1}{1+\gamma}}
   +K_R^{\frac{1}{1+\mu}}
 \right),
\end{aligned}
\end{equation}
where $K_R:=K R^{1+\theta-\frac{n}{q}}$, and
\[
 \varepsilon:=\frac{\theta-\mu-\frac{n}{q}}{1+\mu}.
\]
\end{theorem}

\begin{remark}
For $0<\varepsilon<1$, estimate~\eqref{eq:center-extreme} gives
pointwise $C^{2,\varepsilon}$ regularity at $x_0$, with constant
Taylor polynomial $u(x_0)$. For $\varepsilon\ge1$, we express the
same estimate in terms of the order of vanishing at $x_0$:
\[
 |u(x)-u(x_0)|=O\bigl(|x-x_0|^{2+\varepsilon}\bigr),
 \qquad
 |Du(x)|=O\bigl(|x-x_0|^{1+\varepsilon}\bigr)
 \quad\text{as }x\to x_0.
\]
\end{remark}

\subsection{Proof strategy of Theorems \ref{thm:main}--\ref{thm:extra13}}
The proof of Theorem~\ref{thm:main} follows Caffarelli's perturbation
method \cite{Caf89} and the improvement-of-flatness arguments
of \cite{ART,PST}. Subtracting an affine function introduces a shift
in the gradient, while the source is controlled only in $L^q$. For $\gamma\ge0$, the measure estimate of Kim and Lee \cite{KL} (see also \cite{ISlarge}) gives compactness uniformly in the gradient shift. As the sources
tend to zero in $L^q$, the local Pucci correctors vanish in $C^1$,
allowing us to pass to the limit in the viscosity inequalities.
The limit solves a homogeneous uniformly elliptic equation, so its
interior gradient estimate controls the error in its tangent plane
approximation. By compactness, this yields improvement of flatness
at a fixed scale for solutions with small sources, and rescaling
allows us to iterate the estimate; see Section \ref{sec:proof}.

When $\gamma<0$, division by $\Phi$ at large gradients gives the
source bound $\mathrm{C}|f|\,|Du|^{-\gamma}$, then we use this growth in a doubling-of-variables argument
\cite{BBLL}, with local Pucci correctors to absorb the source
\cite{WY26}, and obtain an interior Lipschitz estimate (Lemma \ref{lem:direct-lip}). On this range, the growth assumptions
give $\frac{t^m}{\Phi(x,t)}\le \mathrm{C}$ for $m=\max\{\mu,0\}$.
Multiplying by this ratio yields the weight $|Du|^m$ and a source bound $\mathrm{C}|f|$, so the preceding iteration (Proposition~\ref{prop:iteration}) applies.

Theorem~\ref{thm:main} thus extends the gradient regularity established by Pimentel-Santos-Teixeira \cite{PST} to general degenerate or singular terms. In this setting, it gives an $L^q$ analogue of the estimates that Baasandorj et al. \cite{BBLL} proved for bounded continuous data.

Nascimento \cite[Theorems~1--3]{Nascimento} showed how pointwise decay of the source
improves gradient regularity and determines the order
of vanishing at a local extremum. When $F$ is independent of $x$, Theorems~\ref{thm:extra12} and~\ref{thm:extra13} give
the corresponding results under a decay assumption on the local
$L^q$ norm of the source. Our estimates allow weights with two
growth indices and recover the results of~\cite[Theorems~1--3]{Nascimento}.

The proof of Theorem~\ref{thm:extra12} distinguishes two cases,
as in \cite[Theorem~1]{Nascimento}. When the gradient at $x_0$ is
small relative to the scale, approximation by homogeneous solutions
controls the first-order Taylor remainder. Otherwise, the rescaled
gradient stays away from zero near the center, where division by
$\Phi$ yields the same bound through a uniformly elliptic estimate; see Section~\ref{Section6.1} below.

For Theorem~\ref{thm:extra13}, we use the extremum assumption
as in \cite[Theorem~3]{Nascimento}. At a local minimum, subtracting
the minimum value gives a nonnegative solution that vanishes at
the center. The Harnack inequality forces every homogeneous limit
to vanish identically. Then the decay of the source allows us to
iterate the Lemma~\ref{lem:extremum-decay} and obtain vanishing of order greater
than two for $u-u(x_0)$. The interior gradient estimate gives
$Du(x)=o(|x-x_0|)$, and hence $D^2u(x_0)=0$; see Section~\ref{Section6.2} for details.

\vspace{2mm}

The paper is organized as follows. In Section~\ref{sec:solutions}, we define $L^q$-viscosity solutions
and record the scaling properties of the equation.
Section~\ref{sec:compactness} establishes an interior H\"older
estimate uniform in the gradient shift and identifies the homogeneous
limits as the source tends to zero in $L^q$.
After proving the Lipschitz estimate for singular equations in Section~\ref{sec:lipschitz}, we use the improvement of flatness in
Section~\ref{sec:iteration} to prove Theorem~\ref{thm:main} and show
that the regularity is sharp.
Finally, In Section~\ref{sec:center}, we show that the improved pointwise $ C^{1,\beta} $ regularity (Theorem~\ref{thm:extra12}), and pointwise $ C^{2, \epsilon}$ regularity at a local extremum (Theorem~\ref{thm:extra13}). Furthermore, the section concludes with examples showing that both orders are sharp.

\vspace{3mm}

\section{Preliminaries}\label{sec:solutions}
Throughout the paper, we consider the following shifted equation
\begin{equation}\label{Section2:eq1}
 \Phi(x,|Du+\xi|)F(D^2u)=f\quad\text{in }B_1,
 \quad \xi\in\R^n.
\end{equation}

\subsection{Definition of viscosity solution}
Now we give the definition of viscosity solution of the shifted equation~\eqref{Section2:eq1}.

\begin{definition}\label{def:solution}
Let $f\in L^q(B_1)$, $q>n$, and $u\in C(B_1)$.
We call $u$ a subsolution if, for every $x_0\in B_1$, either
$u+\xi\cdot x$ is constant in some ball $B_r(x_0)$ and
$f\le0$ almost everywhere there, or every
$\varphi\in W^{2,q}_{\rm loc}(B_1)$ for which $u-\varphi$ has
a local maximum at $x_0$ and $D\varphi(x_0)+\xi\ne0$ satisfies
\[
 \esslimsup_{x\to x_0}
 \bigl[\Phi(x,|D\varphi+\xi|)F(D^2\varphi)-f\bigr]\ge0.
\]
Similarly, we call $u$ a supersolution if, for every $x_0\in B_1$, either
$u+\xi\cdot x$ is constant in some ball $B_r(x_0)$ and
$f\ge0$ almost everywhere there, or every $\varphi\in W^{2,q}_{\rm loc}(B_1)$ for which
$u-\varphi$ has a local minimum at $x_0$ and $D\varphi(x_0)+\xi\ne0$ satisfies
\[
 \essliminf_{x\to x_0}
 \bigl[\Phi(x,|D\varphi+\xi|)F(D^2\varphi)-f\bigr]\le0.
\]
We say that $u $ is an $L^q$-viscosity solution if it
is both an $L^q$-viscosity subsolution and an $L^q$-viscosity
supersolution.
\end{definition}

Since $q>n$, Sobolev embedding gives a continuous representative
of $D\varphi$. If $D\varphi(x_0)+\xi\ne0$, then $|D\varphi+\xi|$
stays bounded away from zero near $x_0$. Hence the operator is
defined almost everywhere on a ball about $x_0$, where
\[
  0<\mathrm{C}_{1}\le\Phi(x,|D\varphi+\xi|)\le \mathrm{C}_{2}<\infty.
\]
Multiplication by a factor with these bounds preserves the
essential-limit inequalities in Definition~\ref{def:solution}.
We use this fact to normalize $\Phi$; see \cite{CCKS} for $L^q$-viscosity solutions. When
$f\in C(B_1)\cap L^\infty(B_1)$, the pointwise definition uses
$C^2$ test functions and evaluates the inequalities at $x_0$,
as in~\cite{BBLL}.

\subsection{Scaling properties}
Let $B_r(x_0)\subset B_1$, $K>0$, and
$$v(x)=\frac{u(x_0+rx)}{K}.$$
Suppose $ u $ is a viscosity solution to~\eqref{eq:main}, then a routine calculations yield
\begin{equation*}
 \widetilde\Phi(x,|Dv|)F_{r,K}(D^2v)=\widetilde f
 \quad\text{in }B_1,
\end{equation*}
where
\[
\begin{aligned}
 F_{r,K}(\mathrm{X})&:=\frac{r^2}{K}F\left(\frac{K}{r^2}\mathrm{X}\right),\\
 \widetilde\Phi(x,t)&:=
 \frac{\Phi(x_0+rx,\frac{K}{r}t)}{\Phi(x_0+rx,\frac{K}{r})},\\
 \widetilde f(x)&:=
 \frac{r^2 f(x_0+rx)}{K\Phi(x_0+rx,\frac{K}{r})}.
\end{aligned}
\]
It is easy to see that $F_{r,K}$
satisfies \hyperref[A1]{\bf (A1)} with the same ellipticity constants, and
$F_{r,K}(0)=0$.
Moreover, $\widetilde{\Phi}(x,1)=1$, and $ \widetilde{\Phi} $ also satisfies \hyperref[A3]{\bf (A3)} with the same growth indices $\gamma,\mu$ and constant $ M $.

Given $\varepsilon>0$, choose
\[
  K:=\max\left\{1,\norm{u}{L^\infty(B_1)}\right\}.
\]
For $0<r\le 1-|x_0|$, we have $\frac{K}{r}\ge1$. Thus
\eqref{eq:powerbounds} yields
\begin{equation}\label{Section2:eq11}
  \Phi\!\left(x_0+rx,\frac{K}{r}\right)
  \ge \frac{1}{BM}\left(\frac{K}{r}\right)^\gamma
  \quad \text{for }x\in B_1.
\end{equation}
Using \eqref{Section2:eq11} and changing variables to $y=x_0+rx$,
we obtain
\begin{equation*}
\begin{aligned}
  \norm{\widetilde f}{L^q(B_1)}
  &\le \frac{BM\,r^{2+\gamma-\frac{n}{q}}}{K^{1+\gamma}}
       \norm{f}{L^q(B_r(x_0))} \\
  &\le \frac{BM\,r^{2+\gamma-\frac{n}{q}}}{K^{1+\gamma}}
       \norm{f}{L^q(B_1)}.
\end{aligned}
\end{equation*}
Since $\gamma>-1$ and $q>n$, then
$2+\gamma-\frac{n}{q} > 0 $. Therefore we may take
\[
  r:=\min\left\{
    1-|x_0|,\,
    \left(
      \frac{\varepsilon K^{1+\gamma}}
           {BM\bigl(1+\norm{f}{L^q(B_1)}\bigr)}
    \right)^{\frac{1}{2+\gamma-\frac{n}{q}}}
  \right\}.
\]
With this choice, we readily obtain
\[
\begin{aligned}
  \norm{v}{L^\infty(B_1)}
  &\le \frac{\norm{u}{L^\infty(B_1)}}{K}\le1, \\[4pt]
  \norm{\widetilde f}{L^q(B_1)}
  &\le \varepsilon\,
       \frac{\norm{f}{L^q(B_1)}}{1+\norm{f}{L^q(B_1)}}
   \le \varepsilon.
\end{aligned}
\]

Consequently, we may assume that
\[
  \norm{u}{L^\infty(B_1)}\le1,\quad   \text{and}  \quad
  \norm{f}{L^q(B_1)}\le\varepsilon.
\]
We call solutions satisfying these conditions normalized
$L^q$-viscosity solutions, with the chosen threshold $\varepsilon$.

\vspace{3mm}

\section{Uniform compactness and homogeneous limits}\label{sec:compactness}

Throughout this section, we assume \hyperref[A1]{\textbf{(A1)}}--\hyperref[A3]{\textbf{(A3)}} with
$n<q<\infty$ and $0\le\gamma\le\mu$. By \eqref{eq:powerbounds},
\begin{equation}\label{eq:phi-lower}
  \Phi(x,t)\ge\frac{1}{BM}\min\{t^\gamma,t^\mu\},
  \quad x\in B_1,\ t>0.
\end{equation}
In particular, $\Phi(x,t)\ge\frac{1}{BM}$ for $t\ge1$.

Given $0\le g\in L^q(B_R)$.
By \cite[Proposition~4.3]{Nor}, we have that the Dirichlet problem
\begin{equation}\label{eq:corrector}
  \begin{cases}
    \mathscr{P}^{-}_{\lambda,\Lambda}(D^2\psi)=g
      & \text{in } B_R,   \\
    \psi=0
      & \text{on } \partial B_R
  \end{cases}
\end{equation}
has a unique strong solution
$\psi\in W^{2,q}(B_R)\cap C^1(\overline{B_R})$.
Since $g\ge0$ and $\psi=0$ on $\partial B_R$, the maximum principle
\cite[Proposition~2.5]{Nor} yields $\psi\le0$ in $B_R$. Besides, we combine the ABP estimate
\cite[Proposition~2.5]{Nor} with the global $W^{2,q}$ estimate
\cite[Proposition~4.3]{Nor} and Sobolev embedding to obtain
\begin{equation}\label{eq:corrector-estimate}
  \frac{\norm{\psi}{L^\infty(B_R)}}{R}
  +\norm{D\psi}{L^\infty(B_R)}
  \le \mathrm{C} R^{1-\frac{n}{q}}\norm{g}{L^q(B_R)},
\end{equation}
where $\mathrm{C}=\mathrm{C}(n,\lambda,\Lambda,q)$.

To estimate the oscillation, we first derive a lower bound for
nonnegative supersolutions from the measure of a superlevel set.

\begin{lemma}\label{lem:wh}
There exist $\kappa_*>0$ and $\eta\in(0,\frac{1}{4})$, depending
only on $n,\lambda,\Lambda$, with the following property.
Let $w\in C(B_1)$ be nonnegative and suppose that
\[
  \mathscr{P}^{-}_{\lambda,\Lambda}(D^2w)\le0
  \quad\text{where } |Dw-\zeta|>\kappa
\]
in the viscosity sense, with $\zeta\in\mathbb{R}^n$ and
$0\le\kappa\le\kappa_*$. Then
\[
  \left|\left\{w\ge\frac{1}{2}\right\}\cap B_{\frac{1}{3}}\right|
  \ge\frac{|B_{\frac{1}{3}}|}{2}
  \quad\Longrightarrow\quad
  \inf_{B_{\frac{1}{3}}}w\ge\eta.
\]
\end{lemma}

\begin{proof}
Let $\mathrm{C},\sigma>0$ be the constants in \cite[Theorem~3.11]{KL}.
Choose $\eta\in(0,\frac{1}{4})$ so that
\[
  \mathrm{C}(8\eta)^\sigma\le\frac{|B_1|}{2},
  \quad \kappa_*=3\eta.
\]
Set
\[
  m:=\inf_{B_{\frac{1}{3}}}w,\quad
  a:=m+\eta,\quad
  W(y):=\frac{1}{a}\,w\!\left(\frac{y}{3}\right)
  \quad (y\in B_3).
\]
Then $W\ge0$ and $\inf_{B_1}W=\frac{m}{a}<1$.
Since $\kappa\le3\eta\le3a$, then the rescaled function $ W $ satisfies
\[
  \mathscr{P}^{-}_{\lambda,\Lambda}(D^2W)-\Lambda|DW|\le0
  \quad\text{where }\left|DW-\frac{\zeta}{3a}\right|>1.
\]
The measure hypothesis and \cite[Theorem~3.11]{KL}, applied
with $t=\frac{1}{4a}$ and zero right-hand side, give
\[
  \frac{|B_1|}{2}
  \le \left|\left\{W\ge\frac{1}{2a}\right\}\cap B_1\right|
  \le \left|\left\{W>\frac{1}{4a}\right\}\cap B_1\right|
  \le \mathrm{C}(4a)^\sigma.
\]
By the choice of $\eta$, we obtain $a\ge2\eta$ and hence
$m=a-\eta\ge\eta$.
\end{proof}

After absorbing the source with a Pucci corrector $\psi$, we apply
Lemma~\ref{lem:wh} to either $v-\psi$ or $1-v-\psi$ to obtain
the following oscillation decay.

\begin{lemma}\label{lem:osc}
There exists $\varepsilon_*>0$, depending only on
$n,\lambda,\Lambda,q$, with the following property.
Let $v\in C(B_1)$ satisfy $0\le v\le1$, and suppose that
\[
  \mathscr{P}^{-}_{\lambda,\Lambda}(D^2v)\le g,\quad
  \mathscr{P}^{+}_{\lambda,\Lambda}(D^2v)\ge-g
  \quad\text{where } |Dv-\zeta|>\kappa
\]
in the $L^q$-viscosity sense. If $\zeta\in\mathbb{R}^n$,
$0\le\kappa\le\frac{\kappa_*}{2}$ and
$0\le g\in L^q(B_1)$ with $\norm{g}{L^q(B_1)}\le\varepsilon_*$,
then
\[
  \operatorname{osc}_{B_{\frac{1}{3}}}v\le1-\frac{\eta}{2}.
\]
\end{lemma}

\begin{proof}
Let $\psi$ solve \eqref{eq:corrector} in $B_1$. By
\eqref{eq:corrector-estimate}, we may choose $\varepsilon_*$ so that
\[
  -\frac{\eta}{2}\le\psi\le0,
  \quad   \text{and}  \quad
  \norm{D\psi}{L^\infty(B_1)}\le\frac{\kappa_*}{2}.
\]

Take $h=v$ or $h=1-v$, with shift $b=\zeta$ or $b=-\zeta$,
respectively. In both cases, we have $h$ satisfies
\begin{equation*}
  \mathscr{P}^-_{\lambda,\Lambda}(D^2h)\le g, \quad   \text{where} \quad |Dh-b|>\kappa.
\end{equation*}
We claim that $h-\psi$ satisfies the hypothesis of
Lemma~\ref{lem:wh} with threshold $\kappa_*$.
Indeed, if $\varphi\in C^2$ touches $h-\psi$ from below at $x_0$
and $|D\varphi(x_0)-b|>\kappa_*$, then $\varphi+\psi$ touches $h$
from below and $|D(\varphi+\psi)-b|>\kappa$ near $x_0$.
By super-additivity and $\mathscr{P}^-_{\lambda,\Lambda}(D^2\psi)=g$, it follows
\[
  \mathscr{P}^-_{\lambda,\Lambda}(D^2\varphi(x_0))
  \le \essliminf_{x\to x_0}
      \bigl[\mathscr{P}^-_{\lambda,\Lambda}
      (D^2(\varphi+\psi)(x))-g(x)\bigr]
  \le 0.
\]

Choose $h\in\{v,1-v\}$ so that $h\ge\frac{1}{2}$ on a set of
measure at least $\frac{1}{2}|B_{\frac{1}{3}}|$ in $B_{\frac{1}{3}}$.
Since $h-\psi\ge h\ge0$, Lemma~\ref{lem:wh} yields
$h-\psi\ge\eta$ in $B_{\frac{1}{3}}$. Using
$\psi\ge-\frac{\eta}{2}$ and $h\le1$, we get
\begin{equation*}
   \operatorname{osc}_{B_{\frac{1}{3}}}v
  =\operatorname{osc}_{B_{\frac{1}{3}}}h
  \le 1-\frac{\eta}{2}.
\end{equation*}
\end{proof}

In the degenerate setting, iterating the oscillation estimate in Lemma~\ref{lem:osc} yields
an interior H\"older estimate uniform in the shift $\xi$.

\begin{proposition}[Interior H\"older estimate: the degenerate case]\label{prop:holder}
Suppose that the assumptions \hyperref[A1]{\textbf{(A1)}}--\hyperref[A3]{\textbf{(A3)}} hold with $0\le\gamma\le\mu$. Given $\xi\in\mathbb{R}^n$ and $0 \leq g\in L^q(B_1)$ for some $ n < q < \infty $. Assume also that $u\in C(B_1)$ satisfies
\begin{equation}\label{eq:shifted-model}
  -g\le \Phi(x,|Du+\xi|)F(D^2u)\le g
  \quad\text{in }B_1
\end{equation}
in the $L^q$-viscosity sense. In addition, there exist $\varepsilon_0>0$ and $\theta' \in(0,1)$, depending only
on $n,\lambda,\Lambda,q,B,M$, such that if
\[
  \norm{u}{L^\infty(B_1)}\le1
  \quad\text{and}\quad
  \norm{g}{L^q(B_1)}\le\varepsilon_0,
\]
then $u\in C^{0,\theta'}_{\mathrm{loc}}(B_1)$. Moreover, for every
$\tau\in(0,1)$, we have
\[
  [u]_{C^{0,\theta'}(B_\tau)}\le \mathrm{C},
\]
where $\mathrm{C}$ depends only on $n,\lambda,\Lambda,q,B,M$ and $\tau$.
In particular, the estimate is independent of $\xi$.
\end{proposition}

\begin{proof}
By \eqref{eq:phi-lower}, we have $\Phi(x,t)\ge\frac{1}{BM}$ for $t\ge1$.
Thus, we may divide
by $\Phi$ in a neighborhood of $x_0$ at $ |Du+\xi|>1 $. By \hyperref[A1]{\textbf{(A1)}}, then \eqref{eq:shifted-model} derives
\[
  \mathscr{P}^{-}_{\lambda,\Lambda}(D^2u)\le BMg,
  \quad  \text{and}  \quad
  \mathscr{P}^{+}_{\lambda,\Lambda}(D^2u)\ge-BMg
  \quad\text{where } |Du+\xi|>1
\]
in the $L^q$-viscosity sense.

Let $\eta,\kappa_*,\varepsilon_*$ be as in Lemma~\ref{lem:osc}, and set
\[
  a=1-\frac{\eta}{2},\quad
  L=\max\left\{1,\frac{2}{\kappa_*}\right\},\quad
  \varepsilon_0=\frac{\varepsilon_*}{BM}.
\]
Fix $x_0\in B_\tau$, put $R=\frac{1-\tau}{2}$, and write
$\omega(r)=\operatorname{osc}_{B_r(x_0)}u$. Now we claim that
\[
  \omega\!\left(\frac{r}{3}\right)
  \le a\,\omega(r)+Lr,
  \quad 0<r\le R.
\]
If $\omega(r)\le Lr$, the claim follows from the monotonicity of
$\omega$. If $\omega(r)>Lr$, we set
\[
  v(y):=\frac{u(x_0+ry)-\inf_{B_r(x_0)}u}{\omega(r)},
  \quad y\in B_1.
\]
Then $0\le v\le1$. The rescaled Pucci inequalities hold where
\[
  \left|Dv+\frac{r\xi}{\omega(r)}\right|
  >\frac{r}{\omega(r)},
\]
with
$g_r(y):=\frac{BM r^2}{\omega(r)}g(x_0+ry)$. Since $\omega(r)>Lr$,
\[
  \frac{r}{\omega(r)}\le\frac{\kappa_*}{2},
  \quad
  \norm{g_r}{L^q(B_1)}
  \le \frac{BM}{L}\,r^{1-\frac{n}{q}}
      \norm{g}{L^q(B_r(x_0))}
  \le\varepsilon_*.
\]
Here we used $q>n$ and $r\le1$. Lemma~\ref{lem:osc} now gives
$\omega(\frac{r}{3})\le a\,\omega(r)$, proving the claim.

Iterating the oscillation estimate and using $3a>1$ and
$\omega(R)\le2$, we derive
\[
  \omega\!\left(\frac{R}{3^k}\right)
  \le a^k\left(\omega(R)
       +\frac{LR}{a}\sum_{j=0}^{k-1}
        \left(\frac{1}{3a}\right)^j\right)
  \le \mathrm{C} a^k.
\]
Taking $\theta=\frac{-\log a}{\log 3}\in(0,1)$ and using the
monotonicity of $\omega$ between consecutive radii, it concludes
\[
  \operatorname{osc}_{B_r(x_0)}u
  \le \mathrm{C}\left(\frac{r}{R}\right)^\theta,
  \quad 0<r\le R.
\]
The estimate holds uniformly for $x_0\in B_\tau$. Given
$x,y\in B_\tau$ with $0<|x-y|\le\frac{R}{2}$, take $x_0=x$
and $r=2|x-y|$ to obtain
\[
  |u(x)-u(y)|\le \mathrm{C}\left(\frac{|x-y|}{R}\right)^\theta.
\]
For $|x-y|>\frac{R}{2}$, the same bound follows from
$\norm{u}{L^\infty(B_1)}\le1$, after increasing $\mathrm{C}$. Hence we finish the proof of Proposition \ref{prop:holder}.
\end{proof}

The following lemma shows that the factor $\Phi(x,|Du|)$ can be removed from the homogeneous equation by an argument similar to that of Imbert and Silvestre \cite[Lemma~6]{IS}.

\begin{lemma}[Cutting lemma]\label{lem:cutting}
Suppose that the assumptions \hyperref[A1]{\textbf{(A1)}}--\hyperref[A3]{\textbf{(A3)}} hold with $0\le\gamma\le\mu$. Let $\xi\in\mathbb{R}^n$ and $u\in C(B_1)$ be a  viscosity solution to
\begin{equation*}
 \Phi(x,|Du|) F(D^2u)=0  \quad   \text{in}   \quad B_{1}.
\end{equation*}
Then $u$ is a viscosity solution of $F(D^2u)=0$ in $B_1$.
\end{lemma}

Finally, we end this section by showing that, as the sources tend
to zero in $L^q$, a subsequence of the solutions converges locally
uniformly to a solution of the limiting homogeneous equation.

\begin{proposition}[Homogeneous limits]\label{prop:stability}
Let $n<q<\infty$ and $0\le\gamma\le\mu$. Assume that $F_j$
satisfy \hyperref[A1]{\textbf{(A1)}} and that $\Phi_j$ satisfy \hyperref[A2]{\textbf{(A2)}}--\hyperref[A3]{\textbf{(A3)}}.
Given $\xi_j\in\mathbb{R}^n$ and $0\le g_j\in L^q(B_1)$. Suppose
that $u_j\in C(B_1)$ satisfy
\[
  -g_j\le \Phi_j(x,|Du_j+\xi_j|)F_j(D^2u_j)\le g_j
  \quad\text{in }B_1
\]
in the $L^q$-viscosity sense, with
\[
  \norm{u_j}{L^\infty(B_1)}\le1,
  \quad
  \norm{g_j}{L^q(B_1)}\longrightarrow0.
\]
Then, after passing to a subsequence, $F_j\to F_\infty$ locally
uniformly on $\mathrm{Sym}(n)$ and $u_j\to u_\infty$ locally
uniformly in $B_1$. The operator $F_\infty$ still satisfies
\hyperref[A1]{\textbf{(A1)}} with the same ellipticity constants, and $u_\infty$
is a viscosity solution of
\[
  F_\infty(D^2u_\infty)=0 \quad\text{in }B_1.
\]
In particular, the conclusion applies to solutions of
$\Phi_j(x,|Du_j+\xi_j|)F_j(D^2u_j)=f_j$ whenever
$\norm{f_j}{L^q(B_1)}\to0$, by taking $g_j=|f_j|$.
\end{proposition}

\begin{proof}
It suffices to consider the inequalities
\[
  -g_j\le \Phi_j(x,|Du_j+\xi_j|)F_j(D^2u_j)\le g_j
  \quad\text{in }B_1,
  \quad
  \norm{g_j}{L^q(B_1)}\to0.
\]
By \hyperref[A1]{\textbf{(A1)}}, the operators $F_j$ are uniformly
Lipschitz on $\mathrm{Sym}(n)$ and vanish at zero.
Proposition~\ref{prop:holder} gives a uniform H\"older estimate
for $u_j$ on each $B_\tau$, $0<\tau<1$, for all sufficiently
large $j$. By Arzel\`a--Ascoli and a diagonal argument, we may
assume that
\[
  F_j\to F_\infty \quad\text{locally uniformly on }\mathrm{Sym}(n),
  \quad   \text{and } \quad
  u_j\to u_\infty \quad\text{locally uniformly in }B_1.
\]
It is easy to see that $F_\infty$ still satisfies \hyperref[A1]{\textbf{(A1)}}. Next we consider the following two cases.

\medskip
\noindent
{\bf Case 1.} $\xi_j\to\xi_\infty\in\mathbb{R}^n$.
Let $\varphi\in C^2(B_1)$ touch $u_\infty$ from above at $x_0$,
with $D\varphi(x_0)+\xi_\infty\ne0$. Replacing $\varphi$ by
$\varphi+|x-x_0|^4$, we may assume that the contact is strict.
Since $D\varphi$ is continuous and $\xi_j\to\xi_\infty$, we can
choose $d\in(0,1)$ and $B_r(x_0)\Subset B_1$ such that, for all
sufficiently large $j$,
\[
  |D\varphi+\xi_j|\ge 2d \quad\text{in }B_r(x_0).
\]
Noting that $\Phi_j(x,t)\ge \mathrm{C}:=\frac{d^\mu}{BM}$ for every $t\ge d$. Let $\psi_j$ be the strong solution of
\[
  \begin{cases}
    \mathscr{P}^{-}_{\lambda,\Lambda}(D^2\psi_j)
      =\frac{g_j}{\mathrm{C}} & \text{in }B_r(x_0),\\[3pt]
    \psi_j=0 & \text{on }\partial B_r(x_0).
  \end{cases}
\]
Since $\norm{g_j}{L^q(B_1)}\to0$, estimate~\eqref{eq:corrector-estimate}
gives $\psi_j\to0$ in $C^1(\overline{B_r(x_0)})$. Thus
$\varphi_j=\varphi-\psi_j$ satisfies $|D\varphi_j+\xi_j|\ge d$
in $B_r(x_0)$ for all large $j$. Using
\hyperref[A1]{\textbf{(A1)}} again and the lower bound for $\Phi_j$,
we obtain, almost everywhere in $B_r(x_0)$,
\begin{equation}\label{eq:corrected-test-inequality}
  \begin{aligned}
    F_j(D^2\varphi_j)
    +\frac{g_j}{\Phi_j(x,|D\varphi_j+\xi_j|)}
    &\le F_j(D^2\varphi)
       -\mathscr{P}^{-}_{\lambda,\Lambda}(D^2\psi_j)
       +\frac{g_j}{\mathrm{C}}
    = F_j(D^2\varphi).
  \end{aligned}
\end{equation}

Let $x_j$ be a maximum point of $u_j-\varphi_j$ on
$\overline{B_r(x_0)}$. By uniform convergence and strict contact
at $x_0$, we have $x_j\to x_0$. For all large $j$, $x_j$ is
therefore an interior point. Testing with $\varphi_j$ at $x_j$,
dividing by $\Phi_j(x,|D\varphi_j+\xi_j|)$ and using \eqref{eq:corrected-test-inequality}, it follows that
\[
  0\le
  \esslimsup_{x\to x_j}
  \left[
    F_j(D^2\varphi_j(x))
    +\frac{g_j(x)}{\Phi_j(x,|D\varphi_j(x)+\xi_j|)}
  \right]
  \le F_j(D^2\varphi(x_j)).
\]
Letting $j\to\infty$, we conclude that
$F_\infty(D^2\varphi(x_0))\ge0$. Applying the same argument to
$-u_j$, with shift $-\xi_j$ and operator $\mathrm{X}\mapsto-F_j(-\mathrm{X})$,
gives $F_\infty(D^2\varphi(x_0))\le0$ whenever $\varphi$ touches
$u_\infty$ from below and $D\varphi(x_0)+\xi_\infty\ne0$.

To remove the restriction $D\varphi(x_0)+\xi_\infty\ne0$, set
$v(x)=u_\infty(x)+\xi_\infty\cdot x$. If $\phi\in C^2(B_1)$
touches $v$ from above or below at $x_0$, then
$\phi-\xi_\infty\cdot x$ touches $u_\infty$ from the same side
and has the same Hessian as $\phi$. Its shifted gradient at $x_0$
is $D\phi(x_0)$, so the preceding viscosity inequalities apply
whenever $D\phi(x_0)\ne0$. If $D\phi(x_0)=0$, the product
$|D\phi(x_0)|F_\infty(D^2\phi(x_0))$ vanishes. Thus $v$ solves
\[
  |Dv|F_\infty(D^2v)=0 \quad\text{in }B_1
\]
in the viscosity sense. Lemma~\ref{lem:cutting} with $\Phi(x,t)=t$
yields $F_\infty(D^2v)=0$. Since $v-u_\infty$ is affine, we
conclude that $F_\infty(D^2u_\infty)=0$ in $B_1$.

\medskip
\noindent
{\bf Case 2.} $|\xi_j|\to\infty$.
Since $|\xi_j|\to\infty$, for any fixed $\varphi\in C^2(B_1)$
touching $u_\infty$ at $x_0$, we have $|D\varphi+\xi_j|\ge2$
on a neighborhood of $x_0$ for all sufficiently large $j$.
Therefore the argument in {\bf Case~1} applies with $d=1$ and
$\mathrm{C}=\frac{1}{BM}$ to every test from above or below. Hence
$u_\infty$ is a viscosity solution of
\begin{equation*}
  F_\infty(D^2u_\infty)=0  \quad  \text{in } B_1.
\end{equation*}
\end{proof}

\vspace{3mm}

\section{Lipschitz estimate for singular equations}
\label{sec:lipschitz}

In this section we establish the interior Lipschitz estimate needed
when $-1<\gamma<0$. For $|Du|>1$, division by $\Phi(x,|Du|)$ gives
a source bound of the form $b(x)|Du|^{-\gamma}$, where $b\in L^q(B_1)$
and $0<-\gamma<1$. We shall use the
Lipschitz estimate to reduce both the singular and mixed cases to viscosity inequalities with a nonnegative power of $|Du|$ in Section~\ref{sec:iteration}.

Now we give the main result in this section.

\begin{lemma}[Interior Lipschitz estimate]\label{lem:direct-lip}
Let $n<q<\infty$ and $0\le a<1$. Assume that $F$ satisfies
\hyperref[A1]{\textbf{(A1)}}. Given $0 \leq b\in L^q(B_1)$,
and suppose that $u\in C(B_1)$ satisfies
\[
  -b(x)|Du|^a\le F(D^2u)\le b(x)|Du|^a
  \quad\text{where } |Du|>1
\]
in the $L^q$-viscosity sense in $B_1$. If
\[
  \norm{u}{L^\infty(B_1)}\le1
  \quad\text{and}\quad
  \norm{b}{L^q(B_1)}\le1,
\]
then, for every $\rho\in(0,1)$,
\[
  [u]_{C^{0,1}(B_\rho)}\le \mathrm{C},
\]
where $\mathrm{C}$ depends only on $n,\lambda,\Lambda,q,a$ and $\rho$.
\end{lemma}

\begin{proof}
Fix $\rho\in(0,1)$ and set $\beta=1-\frac{n}{q}$. Let
\[
  \omega(t)=t-\mathrm{C}_\beta t^{1+\beta},
  \qquad
  \frac{1}{2}\le\omega'(t)\le1,
  \quad 0\le t\le2,
\]
where $\mathrm{C}_\beta>0$ is sufficiently small.

We complete the proof in the following three steps.

\medskip
\noindent
{\bf Step 1. Localization.}
Fix $z\in B_\rho$, set $s=\frac{1+\rho}{2}$ and
$K=\frac{128}{(1-\rho)^2}$, and consider
\[
  \Psi(x,y):=u(x)-u(y)-L\omega(|x-y|)
            -K\bigl(|x-z|^2+|y-z|^2\bigr)
\]
on $\overline B_s\times\overline B_s$. Our goal is to show $\Psi\le0$
for all sufficiently large $L$, uniformly in $z$.

We argue by contradiction, suppose that $\Psi$ has a positive maximum at $(x_0,y_0)$.
Since $\operatorname{osc}_{B_1}u\le2$ and $\omega(t)\ge\frac{t}{2}$, then
\[
  0<d:=|x_0-y_0|\le\frac{4}{L},
  \qquad
  \max\{|x_0-z|,|y_0-z|\}\le\frac{1-\rho}{8}.
\]
In particular, setting $R:=\frac{d}{8}$ gives
$B_R(x_0)\cup B_R(y_0)\subset B_s$.

\medskip
\noindent
{\bf Step 2. Pucci corrections.}
Let $\psi_x$ and $\psi_y$ solve \eqref{eq:corrector} in $B_R(x_0)$
and $B_R(y_0)$, respectively, with source $(4L)^a b$, as in
\cite[Lemma~4.1]{WY26}. By \eqref{eq:corrector-estimate}, both
gradients are bounded by $\delta=\mathrm{C}_0L^a d^\beta$. Since
$d\le\frac{4}{L}$, we have $\frac{\delta}{L}\to0$ as $L\to\infty$.

Set $U=u+\psi_x$ and $V=u-\psi_y$. Let $\varphi\in C^2$ touch
$U$ from above at $x_*$ with $\frac{L}{4}<|D\varphi(x_*)|<2L$.
Then $\varphi-\psi_x$ touches $u$ from above at $x_*$ and, for
large $L$, satisfies $1<|D(\varphi-\psi_x)|<4L$ near $x_*$.
By \hyperref[A1]{\textbf{(A1)}}, we have
\[
  F(D^2(\varphi-\psi_x))+b|D(\varphi-\psi_x)|^a
  \le F(D^2\varphi)
     -\mathscr{P}^{-}_{\lambda,\Lambda}(D^2\psi_x)+(4L)^a b
  =F(D^2\varphi).
\]
The subsolution inequality for $u$ gives $F(D^2\varphi(x_*))\ge0$.
Similarly, if $\varphi$ touches $V$ from below with the same
gradient bounds, testing $u$ with $\varphi+\psi_y$ gives
$F(D^2\varphi(x_*))\le0$.

\medskip
\noindent
{\bf Step 3. Conclusion.}
Set $H=\frac{3\delta}{R}$ and let $(\hat x,\hat y)$ maximize
\[
  \widehat\Psi(x,y)
  :=\Psi(x,y)+\psi_x(x)+\psi_y(y)
   -H\bigl(|x-x_0|^2+|y-y_0|^2\bigr)
\]
on $\overline B_R(x_0)\times\overline B_R(y_0)$. On the boundary,
\[
  \widehat\Psi(x,y)-\widehat\Psi(x_0,y_0)
  \le 2\delta R-HR^2<0,
\]
so the maximum is attained in the interior. Set $t=|\hat x-\hat y|$ and $e=\frac{\hat x-\hat y}{t}$.
Then $|t-d|\le 2R=\frac{d}{4}$. Differentiating the penalty gives
\[
  \max_{i=x,y}|p_i-L\omega'(t)e|
  \le \mathrm{C}_\rho+2HR=\mathrm{C}_\rho+6\delta=o(L).
\]
Since $\frac{1}{2}\le\omega'(t)\le1$, both test gradients satisfy
$\frac{L}{4}<|p_i|<2L$ for large $L$.

Now we apply the Ishii-Lions lemma \cite[Theorem~3.2]{CIL} to $U$ and $V$
at $(\hat x,\hat y)$. By {\bf Step~2}, the matrices $\mathrm{X},\mathrm{Y}$ satisfy $F(\mathrm{X})\ge0\ge F(\mathrm{Y})$.
Testing the upper matrix inequality on $(h,h)$, $|h|=1$, and on
$(e,-e)$ gives
\[
  \begin{aligned}
    \lambda_{\max}(\mathrm{X}-\mathrm{Y})
      &\le 4(K+H)+o(1),\\
    \langle(\mathrm{X}-\mathrm{Y})e,e\rangle
      &\le 4L\omega''(t)+4(K+H)+o(1).
  \end{aligned}
\]
Applying \hyperref[A1]{\textbf{(A1)}} and letting the parameter
in \cite[Theorem~3.2]{CIL} tend to zero, we obtain
\[
  0\le 4\lambda L\omega''(t)+4n\Lambda(K+H).
\]
Since $-\omega''(t)\ge \mathrm{C}_{1} d^{\beta-1}$, $H\le \mathrm{C} L^a d^{\beta-1}$
and $d\le1$ for $L\ge4$, it follows that
\[
  \mathrm{C}_{1}L\le \mathrm{C}K d^{1-\beta}+\mathrm{C}L^a\le \mathrm{C}K+\mathrm{C}L^a.
\]
As $a<1$, this is impossible for sufficiently large $L$.

Hence $\Psi\le0$. Taking $z=y$ and using $\omega(t)\le t$, we find
that, for all $x,y\in B_\rho$,
\[
  u(x)-u(y)\le L\omega(|x-y|)+K|x-y|^2
  \le (L+2K)|x-y|.
\]
Interchanging $x$ and $y$ gives the desired estimate.
\end{proof}

\vspace{3mm}

\section{Proof of Theorem~\ref{thm:main}}
\label{sec:iteration}\label{sec:proof}

In this section, we first prove improvement of flatness for $ \gamma\ge0 $. Then we iterate to obtain affine approximations at every scale.
Finally, we use the Lipschitz estimate to treat $-1< \gamma<0$
and complete the proof of Theorem~\ref{thm:main}.

\begin{lemma}[Improvement of flatness]\label{lem:flatness}
Assume that $F$ and $\Phi$ satisfy
\hyperref[A1]{\textbf{(A1)}}--\hyperref[A3]{\textbf{(A3)}}
with $0\le\gamma\le\mu$. Let $\xi\in\mathbb{R}^n$ and
$0 \leq g\in L^q(B_1)$ for some $ n < q < \infty$. Suppose that $u\in C(B_1)$
satisfies
\[
  -g\le\Phi(x,|Du+\xi|)F(D^2u)\le g \quad\text{in }B_1
\]
in the $L^q$-viscosity sense and $\norm{u}{L^\infty(B_1)}\le1$.

For every $0<\alpha<\alpha_0$, there exist $\rho\in(0,\frac{1}{4})$,
$\varepsilon_0>0$ and $\mathrm{C}_0\ge1$ such that, if
$\norm{g}{L^q(B_1)}\le\varepsilon_0$, then there is an affine
function $\ell(x)=a+b\cdot x$ satisfying
\begin{equation}\label{eq:flatness}
  |a|+|b|\le \mathrm{C}_0,\qquad
  \norm{u-\ell}{L^\infty(B_\rho)}\le\rho^{1+\alpha}.
\end{equation}
\end{lemma}

\begin{proof}
Let $h$ solve
$F(D^2h)=0$ in $B_1$. If $\norm{h}{L^\infty(B_1)}\le1$, the interior $ C^{1, \alpha_{0}}$
estimates give
\[
  |h(0)|+|Dh(0)|\le \mathrm{C}_1,\qquad
  \sup_{x\in B_r}|h(x)-h(0)-Dh(0)\cdot x|
  \le \mathrm{C}_1 r^{1+\alpha_0}
  \quad\left(0<r\le\frac{1}{4}\right).
\]
Choose $\rho\in(0,\frac{1}{4})$ so that
$\mathrm{C}_1\rho^{\alpha_0-\alpha}\le\frac{1}{2}$. By Proposition~\ref{prop:stability}, every sequence satisfying
the hypotheses of the lemma with $\norm{g_j}{L^q(B_1)}\to0$
has a subsequence converging uniformly on $\overline{B_\rho}$
to such a homogeneous solution. Since the shifts $\xi_j$ are
arbitrary, there exists $\varepsilon_0>0$, independent of $\xi$,
such that whenever $\norm{g}{L^q(B_1)}\le\varepsilon_0$, we can
choose $h$ with
\[
  \norm{u-h}{L^\infty(B_\rho)}\le\frac{1}{2}\rho^{1+\alpha}.
\]

Set $\ell(x)=h(0)+Dh(0)\cdot x$. The choice of $\rho$ gives
\[
  \begin{aligned}
    \norm{u-\ell}{L^\infty(B_\rho)}
    &\le \norm{u-h}{L^\infty(B_\rho)}
        +\norm{h-\ell}{L^\infty(B_\rho)} \\
    &\le \frac{1}{2}\rho^{1+\alpha}+\mathrm{C}_1\rho^{1+\alpha_0}
     \le \rho^{1+\alpha}.
  \end{aligned}
\]
Since $|h(0)|+|Dh(0)|\le \mathrm{C}_1$, this proves
\eqref{eq:flatness} with $\mathrm{C}_0=\max\{1,\mathrm{C}_1\}$.
\end{proof}

\begin{proposition}[Affine approximation]\label{prop:iteration}
Under the hypotheses of Lemma~\ref{lem:flatness} on $F$ and $\Phi$. Let
\[
  \alpha:=\min\left\{\alpha_0^-,
          \frac{1-\frac{n}{q}}{1+\mu}\right\}.
\]
There exist constants $\varepsilon_*>0$ and $\mathrm{C}>0$, depending only on
$n,\lambda,\Lambda,q,\gamma,\mu,M$ and $\alpha$, such that the following holds.
If $u\in C(B_1)$ satisfies
\[
  -g\le\Phi(x,|Du+\xi|)F(D^2u)\le g \quad\text{in }B_1
\]
in the $L^q$-viscosity sense, with $\xi\in\mathbb R^n$, $ g \geq 0 $,
$\norm{u}{L^\infty(B_1)}\le1$ and $\norm{g}{L^q(B_1)}\le\varepsilon_*$,
then there is $b_\infty\in\mathbb R^n$ such that
\begin{equation}\label{eq:pointwise}
  |b_\infty|\le \mathrm{C},\quad
  \sup_{B_r}|u(x)-u(0)-b_\infty\cdot x|\le \mathrm{C}r^{1+\alpha}.
\end{equation}
for every $ 0<r\le\frac{1}{2} $.
\end{proposition}

\begin{proof}
Let $\rho,\varepsilon_0,\mathrm{C}_0$ be the constants in
Lemma~\ref{lem:flatness} with $B=1$. Set
$\varepsilon_*=\frac{\varepsilon_0}{M}$ and $r_k=\rho^k$.
We construct affine functions $\ell_k(x)=a_k+b_k\cdot x$ such that
\begin{equation}\label{eq:iterbounds}
  \norm{u-\ell_k}{L^\infty(B_{r_k})}\le r_k^{1+\alpha}.
\end{equation}
Since $\norm{u}{L^\infty(B_1)}\le1$, we may take $\ell_0=0$.

\medskip
\noindent
{\bf Step 1. Rescaling.}
Suppose that \eqref{eq:iterbounds} holds for some $k\ge0$. Define
\[
  v_k(x)=\frac{u(r_kx)-\ell_k(r_kx)}{r_k^{1+\alpha}},
  \qquad
  \xi_k=\frac{\xi+b_k}{r_k^\alpha}.
\]
Then $\norm{v_k}{L^\infty(B_1)}\le1$, and $v_k$ satisfies
\[
  -g_k\le\Phi_k(x,|Dv_k+\xi_k|)F_k(D^2v_k)\le g_k
  \quad\text{in }B_1
\]
in the $L^q$-viscosity sense, where
\begin{equation}\label{eq:rescaled}
  \begin{aligned}
    F_k(\mathrm{X})      &= r_k^{1-\alpha}F(r_k^{\alpha-1}\mathrm{X}),\\
    \Phi_k(x,t) &= \frac{\Phi(r_kx,r_k^\alpha t)}
                        {\Phi(r_kx,r_k^\alpha)},\\
    g_k(x)      &= \frac{r_k^{1-\alpha}g(r_kx)}
                        {\Phi(r_kx,r_k^\alpha)}.
  \end{aligned}
\end{equation}
The operator $F_k$ still satisfies \hyperref[A1]{\textbf{(A1)}}. Likewise, $\Phi_k(x,1)=1$, and $\Phi_k$
satisfies \hyperref[A3]{\textbf{(A3)}} with the same $\gamma,\mu,M$.
Since $r_k^\alpha\le1$, \eqref{eq:powerbounds} gives
$\Phi(r_kx,r_k^\alpha)\ge\frac{r_k^{\alpha\mu}}{M}$.
A change of variables therefore yields
\begin{equation}\label{eq:sourceiteration}
  \begin{aligned}
    \norm{g_k}{L^q(B_1)}
    &\le M r_k^{1-\frac{n}{q}-\alpha(1+\mu)}
           \norm{g}{L^q(B_{r_k})}
    \le M\norm{g}{L^q(B_1)}
     \le \varepsilon_0.
  \end{aligned}
\end{equation}
The second inequality uses $1-\frac{n}{q}-\alpha(1+\mu)\ge0$.

\medskip
\noindent
{\bf Step 2. Affine approximation.}
Applying Lemma~\ref{lem:flatness} to $v_k$, we obtain an affine
function $L_k(x)=A_k+B_k\cdot x$ such that
\[
  |A_k|+|B_k|\le \mathrm{C}_0,\qquad
  \norm{v_k-L_k}{L^\infty(B_\rho)}\le\rho^{1+\alpha}.
\]
Returning to the original variables, set
\[
  \ell_{k+1}(x)
  =\ell_k(x)+r_k^{1+\alpha}A_k+r_k^\alpha B_k\cdot x.
\]
Since $r_{k+1}=\rho r_k$, we have
\[
  \norm{u-\ell_{k+1}}{L^\infty(B_{r_{k+1}})}
  =r_k^{1+\alpha}\norm{v_k-L_k}{L^\infty(B_\rho)}
  \le r_{k+1}^{1+\alpha}.
\]
This completes the induction. The coefficients satisfy
\begin{equation}\label{eq:increments}
  |a_{k+1}-a_k|\le \mathrm{C}_0r_k^{1+\alpha},\qquad
  |b_{k+1}-b_k|\le \mathrm{C}_0r_k^\alpha.
\end{equation}

\medskip
\noindent
{\bf Step 3. Passage to the limit.}
Since $r_k^\alpha=\rho^{k\alpha}$, summing \eqref{eq:increments}
gives $b_k\to b_\infty$, with
\[
  |b_\infty-b_k|\le\frac{\mathrm{C}_0r_k^\alpha}{1-\rho^\alpha},
  \qquad
  |b_\infty|\le\frac{\mathrm{C}_0}{1-\rho^\alpha}.
\]
Evaluating \eqref{eq:iterbounds} at the origin also gives
$|a_k-u(0)|\le r_k^{1+\alpha}$. Thus, for
$\ell_\infty(x)=u(0)+b_\infty\cdot x$, we have
\[
  \begin{aligned}
    \norm{u-\ell_\infty}{L^\infty(B_{r_k})}
    &\le \norm{u-\ell_k}{L^\infty(B_{r_k})}
         +|a_k-u(0)|+r_k|b_k-b_\infty|\\
    &\le \left(2+\frac{\mathrm{C}_0}{1-\rho^\alpha}\right)r_k^{1+\alpha}.
  \end{aligned}
\]
Finally, given $0<r\le\frac{1}{2}$, choose $k$ so that
$r_{k+1}<r\le r_k$. Since $B_r\subset B_{r_k}$ and
$r_k<\frac{r}{\rho}$, the last estimate gives
$\norm{u-\ell_\infty}{L^\infty(B_r)}\le \mathrm{C}r^{1+\alpha}$.
This proves \eqref{eq:pointwise}.
\end{proof}

\vspace{2mm}

With these preparations in hand, we now give the proof of Theorem~\ref{thm:main}.

\begin{proof}[Proof of Theorem~\ref{thm:main}]
The case $u\equiv0$ is immediate. Otherwise, let $D\ge BM^2$
be chosen below and set
\[
  K:=4\norm{u}{L^\infty(B_1)}
    +\bigl(D\norm{f}{L^q(B_1)}\bigr)^{\frac{1}{1+\gamma}}
    +\bigl(D\norm{f}{L^q(B_1)}\bigr)^{\frac{1}{1+\mu}}.
\]
Then $v:=\frac{u}{K}$ solves
\begin{equation*}
  \widehat\Phi(x,|Dv|)\widehat F(D^2v)=\widehat f \quad  \text{in } B_1,
\end{equation*}
in the $ L^{q}$-viscosity sense, where
\[
  \widehat F(\mathrm{X})=\frac{F(K\mathrm{X})}{K},\qquad
  \widehat\Phi(x,t)=\frac{\Phi(x,Kt)}{\Phi(x,K)},\qquad
  \widehat f(x)=\frac{f(x)}{K\Phi(x,K)}.
\]
One can easily see that $ \widehat F $ satisfies \hyperref[A1]{\bf (A1)} and $\widehat\Phi(x,1)=1$. By \eqref{eq:powerbounds}, one derives
\[
  K\Phi(x,K)\ge\frac{\min\{K^{1+\gamma},K^{1+\mu}\}}{BM}
  \ge\frac{D\norm{f}{L^q(B_1)}}{BM}.
\]
Thus $\norm{v}{L^\infty(B_1)}\le\frac{1}{4}$ and
$\norm{\widehat f}{L^q(B_1)}\le\frac{BM}{D}$.

If $\gamma\ge0$, the conclusion follows directly from
Proposition~\ref{prop:iteration}. It remains to consider $-1<\gamma<0$. For $t>1$, the growth
assumption gives $\frac{1}{\widehat\Phi(x,t)}\le Mt^{-\gamma}$.
Thus Lemma~\ref{lem:direct-lip} applies with $a=-\gamma$ and
$b=M|\widehat f|$, since $\norm{b}{L^q(B_1)}\le1$. In particular,
\[
  [v]_{C^{0,1}(B_{\frac{3}{4}})}\le L,
\]
where $L$ is independent of $D$. Set $m=\max\{\mu,0\}$. By \eqref{eq:powerbounds},
\begin{equation}\label{eq:bounded-gradient-ratio}
  \frac{t^m}{\widehat\Phi(x,t)}
  \le \mathrm{C}_*:=M(L+1)^{m-\gamma},
  \quad 0<t\le L+1,
\end{equation}
which implies
\[
  -\mathrm{C}_*|\widehat f|\le |Dv|^m\widehat F(D^2v)
  \le \mathrm{C}_*|\widehat f|
  \quad\text{in }B_{\frac{3}{4}}.
\]

Choose $D$ so that $\frac{\mathrm{C}_*BM}{D}\le\varepsilon_*$, where
$\varepsilon_*$ is given by Proposition~\ref{prop:iteration}
with both growth indices equal to $m$. Applying the Proposition~\ref{prop:iteration}
on each ball $B_{\frac{1}{4}}(x_0)$, $x_0\in B_{\frac{1}{2}}$,
after rescaling to $B_1$, gives a uniform affine approximation
of order $1+\alpha$. Hence
$\norm{v}{C^{1,\alpha}(B_{\frac{1}{2}})}\le \mathrm{C}$
by \cite[Theorem~6.1]{CSS}. Returning to $u=Kv$ proves the desired estimate \eqref{eq:mainestimate}.
\end{proof}

\vspace{2mm}

\subsection{Sharpness of regularity}\label{sec:sharpness}

We show that the data exponent
\[
  \alpha_d=\frac{1-\frac{n}{q}}{1+\max\{\mu,0\}}
\]
is optimal even for $F(\mathrm{X})=\operatorname{tr}\mathrm{X}$. Take
$\Phi(x,t)=t^\mu$, which satisfies the growth assumptions for
every $-1<\gamma\le\mu$.

Choose $\eta\in C_c^\infty(B_{\frac{1}{2}})$ with nonconstant
gradient and $\norm{D\eta}{L^\infty}\le\frac{1}{2}$. For
$0<\varepsilon<1$, set
\[
  u_\varepsilon(x)
  =\ell(x)+\varepsilon^{1+\alpha_d}
    \eta\!\left(\frac{x}{\varepsilon}\right),
  \qquad
  \ell(x)=
  \begin{cases}
    0,   & \mu\ge0,\\
    x_1, & -1<\mu<0.
  \end{cases}
\]
Let $f_\varepsilon=|Du_\varepsilon|^\mu\Delta u_\varepsilon$,
with $f_\varepsilon=\Delta u_\varepsilon$ when $\mu=0$.
For $\mu>0$, we have
$|Du_\varepsilon|\le\frac{1}{2}\varepsilon^{\alpha_d}$.
For $\mu<0$, the affine term ensures that
$\frac{1}{2}\le |Du_\varepsilon|\le\frac{3}{2}$.
Since
\[
  \Delta u_\varepsilon(x)
  =\varepsilon^{\alpha_d-1}
    \Delta\eta\!\left(\frac{x}{\varepsilon}\right),
\]
a change of variables gives
\[
  \norm{f_\varepsilon}{L^q(B_1)}
  \le \mathrm{C}\varepsilon^{\alpha_d(1+\max\{\mu,0\})-1+\frac{n}{q}}
  =\mathrm{C}.
\]
The norms $\norm{u_\varepsilon}{L^\infty(B_1)}$ are also
uniformly bounded.

Now fix $z,w\in B_{\frac{1}{2}}$ with $D\eta(z)\ne D\eta(w)$.
For every $\alpha_d<\beta\le1$,
\[
  [Du_\varepsilon]_{C^{0,\beta}(B_{\frac{1}{2}})}
  \ge
  \frac{|D\eta(z)-D\eta(w)|}{|z-w|^\beta}
  \,\varepsilon^{\alpha_d-\beta}
  \longrightarrow\infty
  \qquad\text{as }\varepsilon\to0.
\]
Thus no larger exponent yields a uniform interior $C^{1,\beta}$
estimate in terms of $\norm{u}{L^\infty(B_1)}$ and
$\norm{f}{L^q(B_1)}$. This proves sharpness in both the
degenerate and singular ranges. The same example applies to the
mixed class $\gamma<0\le\mu$, since that class includes $t^\mu$.

\vspace{3mm}

\section{Proofs of Theorems \ref{thm:extra12} and \ref{thm:extra13}}\label{sec:center}

In this section, we first prove the pointwise $C^{1,\beta}$ estimate in
Theorem~\ref{thm:extra12} under the decay assumption on $f$.
We then prove Theorem~\ref{thm:extra13}, showing that
$D^2u(x_0)=0$ at a local extremum if $\theta>\mu+\frac{n}{q}$.
Finally, we give examples showing that the data exponents in Theorems \ref{thm:extra12} and \ref{thm:extra13} are sharp.

\subsection{Pointwise $C^{1,\beta}$ regularity}\label{Section6.1}

We prove Theorem~\ref{thm:extra12} by adapting the argument in
\cite[Theorem~1]{Nascimento} to the $L^q$ decay condition
\hyperref[A4]{\textbf{(A4)}}. At scales $r$ where the gradient at
the center is small relative to $r^\beta$, approximation by homogeneous
solutions controls the error in the tangent plane approximation.
At the remaining scales, the rescaled gradient stays bounded away
from zero near the center, so we can divide by $\Phi$ and apply
a uniformly elliptic estimate.

We first prove the following decay estimate when $|Du(0)|$ is small.

\begin{lemma}\label{lem:point-unit}
Assume that $F$ and $\Phi$ satisfy
\hyperref[A1]{\textbf{(A1)}}--\hyperref[A3]{\textbf{(A3)}} with
$0\le\gamma\le\mu$ and $\Phi(x,1)=1$ for all $x\in B_1$.
Let $n<q<\infty$ and let $g\in L^q(B_1)$ be nonnegative.
Suppose that $u\in C(B_1)$ satisfies $u(0)=0$,
$\norm{u}{L^\infty(B_1)}\le1$, and
\[
  -g\le \Phi(x,|Du|)F(D^2u)\le g
  \quad\text{in }B_1
\]
in the $L^q$-viscosity sense. For every $0<\beta<\alpha_0$, there exist
$\rho\in(0,\frac{1}{4})$, $\eta>0$, $\delta\in(0,1)$ and $\mathrm{C}>0$,
depending only on $n,\lambda,\Lambda,q,\gamma,\mu,M$ and $\beta$,
such that whenever $\norm{g}{L^q(B_1)}\le\delta$, we have
\[
  \sup_{B_{\frac{1}{2}}}|Du|\le \mathrm{C}.
\]
If, in addition, $|Du(0)|\le\eta$, then
\[
  \sup_{B_\rho}|u|\le\rho^{1+\beta}.
\]
\end{lemma}

\begin{proof}
Fix $0<\sigma<\min\{\alpha_0,\frac{1-\frac{n}{q}}{1+\mu}\}$.
For $z\in B_{\frac{1}{2}}$, apply Proposition~\ref{prop:iteration} with exponent $\sigma$ to
$y\mapsto u(z+\frac{y}{2})$. After normalization, the source bound is
\[
  \widetilde g(y):=\frac{g(z+\frac{y}{2})}{4\Phi(z+\frac{y}{2},2)},
  \quad
  \norm{\widetilde g}{L^q(B_1)}
  \le M\,2^{\frac{n}{q}-2-\gamma}\norm{g}{L^q(B_1)}.
\]
Thus, for $\delta$ sufficiently small, Proposition~\ref{prop:iteration} gives
$|Du(z)|\le \mathrm{C}$, and at the origin,
\[
  \sup_{B_s}|u(x)-Du(0)\cdot x|\le \mathrm{C}s^{1+\sigma},
\]
for every $ 0<s\le\frac{1}{4} $. Let $\mathrm{C}_h$ be the constant in the interior $C^{1,\alpha_0}$
estimate for $ F_\infty(D^2h)=0 $ in $ B_{1} $, where $ F_\infty $ satisfies \hyperref[A1]{\textbf{(A1)}}. Since $\beta<\alpha_0$,
we may fix $\rho\in(0,\frac{1}{4})$ such that
\[
  \mathrm{C}_h\rho^{\alpha_0-\beta}\le\frac{1}{2}.
\]
If the decay estimate failed at this radius, there would exist
normalized functions $u_j$ with $g_j$ such that
\[
  |Du_j(0)|+\norm{g_j}{L^q(B_1)}\longrightarrow0,
  \qquad
  \sup_{B_\rho}|u_j|>\rho^{1+\beta}.
\]
By Proposition~\ref{prop:stability}, a subsequence converges
locally uniformly to a homogeneous solution $h$ with $h(0)=0$.
Since $Du_j(0)\to0$, passing to the limit in the preceding
affine estimate yields
\[
  \sup_{B_s}|h|\le \mathrm{C}s^{1+\sigma}
\]
for every $ 0<s\le\frac{1}{4} $. It follows that $Dh(0)=0$. Therefore we combine the interior $ C^{1, \alpha_0}$ estimate for $ h $ and the choice of $\rho$ to obtain
\[
  \sup_{B_\rho}|h|\le \mathrm{C}_h\rho^{1+\alpha_0}
  \le\frac{1}{2}\rho^{1+\beta}.
\]
On the other hand, uniform convergence on $\overline{B_\rho}$
gives $\sup_{B_\rho}|h|\ge\rho^{1+\beta}$, a contradiction.
\end{proof}

Iterating Lemma~\ref{lem:point-unit} gives the desired estimate
at each scale where the smallness condition on the gradient holds.

\begin{lemma}\label{lem:point-small}
Assume that $F$ and $\Phi$ satisfy
\hyperref[A1]{\textbf{(A1)}}--\hyperref[A3]{\textbf{(A3)}} with
$0\le\gamma\le\mu$ and $\Phi(x,1)=1$ for all $x\in B_1$.
Let $n<q<\infty$, and fix $\theta\ge0$ and $0<\beta<\alpha_0$
such that
\[
  (1+\mu)\beta\le 1+\theta-\frac{n}{q}.
\]
Let $\eta$ and $\delta$ be the constants in
Lemma~\ref{lem:point-unit} corresponding to $\beta$. Suppose that $u\in C(B_1)$ satisfies $u(0)=0$,
$\norm{u}{L^\infty(B_1)}\le1$, and
\[
  -g\le\Phi(x,|Du|)F(D^2u)\le g
  \quad\text{in }B_1
\]
in the $L^q$-viscosity sense, where $ 0 \leq g\in L^q(B_1)$ satisfies
\begin{equation}\label{lemma6.2:eq1}
  \norm{g}{L^q(B_s)}\le\frac{\delta}{M}s^\theta
\end{equation}
for every $ 0<s\le1 $. Fix $0<r\le1$ and assume that $|Du(0)|\le\eta r^\beta$.
Then we have
\begin{equation}\label{lemma6.2:eq2}
  \sup_{B_r}|u|+r\sup_{B_{\frac{r}{2}}}|Du|
  \le \mathrm{C}r^{1+\beta},
\end{equation}
where $\mathrm{C}$ depends only on $n,\lambda,\Lambda,q,\gamma,\mu,M$
and $\beta$.
\end{lemma}

\begin{proof}
For $0<t\le1$, set
\[
  u_t(y):=\frac{u(ty)}{t^{1+\beta}}, \qquad y\in B_1,
\]
then a routine calculation yields $u_t$ satisfies
\[
  -g_t\le\Phi_t(y,|Du_t|)F_t(D^2u_t)\le g_t
  \quad\text{in }B_1
\]
in the $L^q$-viscosity sense, where
\[
  \begin{aligned}
    F_t(\mathrm{X})      &:=t^{1-\beta}F(t^{\beta-1}\mathrm{X}),\\
    \Phi_t(y,z) &:=\frac{\Phi(ty,t^\beta z)}{\Phi(ty,t^\beta)},\\
    g_t(y)      &:=\frac{t^{1-\beta}g(ty)}{\Phi(ty,t^\beta)}.
  \end{aligned}
\]
The rescaling preserves the ellipticity and growth constants, and
$\Phi_t(y,1)=1$. Since $t^\beta\le1$ and $\Phi(ty,1)=1$, the
growth assumption gives $\Phi(ty,t^\beta)\ge\frac{t^{\beta\mu}}{M}$.
Changing variables $x=ty$ and applying the decay assumption on
$B_{ts}$, we obtain, for every $0<s\le1$,
\begin{equation}\label{eq:point-forcing}
  \begin{aligned}
    \norm{g_t}{L^q(B_s)}
    &\le M t^{1-(1+\mu)\beta-\frac{n}{q}}
           \norm{g}{L^q(B_{ts})}\\
    &\le \delta\,t^{1+\theta-\frac{n}{q}-(1+\mu)\beta}s^\theta
     \le \delta s^\theta,
  \end{aligned}
\end{equation}
where the last inequality also holds when $ (1+\mu)\beta=1+\theta-\frac{n}{q} $.

Let $\rho$ be the radius in Lemma~\ref{lem:point-unit}, and choose
$j\ge0$ so that $\rho^{j+1}<r\le\rho^j$. For $r\le t\le1$, from \eqref{lemma6.2:eq1}, we find
\[
  |Du_t(0)|=t^{-\beta}|Du(0)|
  \le\eta\left(\frac{r}{t}\right)^\beta\le\eta.
\]
Moreover, $u_t(0)=0$ and \eqref{eq:point-forcing} with $s=1$
gives $\norm{g_t}{L^q(B_1)}\le\delta$. Hence, whenever
$\norm{u_t}{L^\infty(B_1)}\le1$, Lemma~\ref{lem:point-unit} yields
\[
  \norm{u_{\rho t}}{L^\infty(B_1)}
  =\rho^{-(1+\beta)}\norm{u_t}{L^\infty(B_\rho)}
  \le1.
\]
By a standard iteration argument, we obtain $\norm{u_{\rho^j}}{L^\infty(B_1)}\le1$. The gradient
estimate in Lemma~\ref{lem:point-unit} then gives
$$\sup_{B_{\frac{1}{2}}}|Du_{\rho^j}|\le \mathrm{C}.$$

Returning to $u$ and using $r\le\rho^j<\frac{r}{\rho}$, we conclude
that
\[
  \sup_{B_r}|u|\le(\rho^j)^{1+\beta}\le \mathrm{C} r^{1+\beta},
  \quad
  \sup_{B_{\frac{r}{2}}}|Du|\le \mathrm{C}(\rho^j)^\beta\le \mathrm{C} r^\beta,
\]
which proves the desired estimate \eqref{lemma6.2:eq2}.
\end{proof}

We next consider the case in which the gradient at the center is nonzero.

\begin{lemma}\label{lem:point-noncritical}
Let $v$ be an $L^q$-viscosity solution of
\[
  \Phi(x,|Dv|)F(D^2v)=f
  \quad\text{in }B_1.
\]
Suppose that $\norm{v}{L^\infty(B_1)}\le L$, $|Dv(0)|\ge\kappa>0$,
and that, for some $\theta\ge0$,
\begin{equation}\label{lemma6.3:eq1}
  \norm{f}{L^q(B_s)}\le s^\theta
  \quad\text{for every }s\in(0,1].
\end{equation}
If $\beta\le1+\theta-\frac{n}{q}$, then
\begin{equation}\label{lemma6.3:eq2}
  \sup_{B_r}|v(x)-v(0)-Dv(0)\cdot x|
  +r\sup_{B_{\frac{r}{2}}}|Dv-Dv(0)|
  \le \mathrm{C}r^{1+\beta}
\end{equation}
for every $ 0<r\le1 $, where $\mathrm{C}$ depends only on $n,\lambda,\Lambda,q,\gamma,\mu,M$,
$\beta$, $L$ and $\kappa$.
\end{lemma}

\begin{proof}
Since $\norm{v}{L^\infty(B_1)}\le L$ and $\norm{f}{L^q(B_1)}\le1$,
Theorem~\ref{thm:main} gives, for some $\sigma>0$,
\[
  \norm{Dv}{L^\infty(B_{\frac{1}{2}})}
  +[Dv]_{C^{0,\sigma}(B_{\frac{1}{2}})}\le \mathrm{C}_0.
\]
Choose $\tau\in(0,\frac{1}{2})$ so that
$\mathrm{C}_0\tau^\sigma\le\frac{\kappa}{2}$. Since $|Dv(0)|\ge\kappa$,
we have $|Dv|\ge\frac{\kappa}{2}$ in $B_\tau$.

If a test function $\varphi$ touches $v$ at $x_0\in B_\tau$,
then $D\varphi(x_0)=Dv(x_0)$. By continuity,
$|D\varphi|\ge\frac{\kappa}{4}$ near $x_0$. Therefore the growth assumptions give $\Phi(x,|D\varphi|)\ge \mathrm{C}_\kappa$, where
\[
  \mathrm{C}_\kappa:=\frac{1}{M}\min\left\{1,
                 \left(\frac{\kappa}{4}\right)^\mu\right\}.
\]
It follows from the $L^q$-viscosity inequalities for $v$ that
\begin{equation}\label{eq:noncritical-elliptic}
  -\frac{|f|}{\mathrm{C}_\kappa}\le F(D^2v)\le\frac{|f|}{\mathrm{C}_\kappa}
  \quad\text{in }B_\tau.
\end{equation}

Subtract the tangent plane at the origin and set
\[
  z(y):=\frac{v(\tau y)-v(0)-\tau Dv(0)\cdot y}{H},
  \quad y\in B_1,
\]
where $H\ge1$ will be chosen below. Then $z(0)=0$ and $Dz(0)=0$.
By \eqref{eq:noncritical-elliptic}, $z$ satisfies
\[
  -\widetilde g\le\widetilde F(D^2z)\le\widetilde g
  \quad\text{in }B_1,
\]
where
\[
  \widetilde F(\mathrm{X}):=\frac{\tau^2}{H}
                  F\!\left(\frac{H}{\tau^2}\mathrm{X}\right),
  \quad   \text{and}   \quad
  \widetilde g(y):=\frac{\tau^2}{\mathrm{C}_\kappa H}|f(\tau y)|.
\]
It is easy to see the operator $\widetilde F$ still \hyperref[A1]{\textbf{(A1)}}.
For every $s\in(0,1]$, \eqref{lemma6.3:eq1} gives
\[
  \norm{\widetilde g}{L^q(B_s)}
  =\frac{\tau^{2-\frac{n}{q}}}{\mathrm{C}_\kappa H}
    \norm{f}{L^q(B_{\tau s})}
  \le\frac{\tau^{2+\theta-\frac{n}{q}}}{\mathrm{C}_\kappa H}s^\theta.
\]

Let $\delta$ be the constant in Lemma~\ref{lem:point-unit} for
$\Phi\equiv1$. Choose $H\ge 2L+\tau \mathrm{C}_0$ large enough that
$\frac{1}{\mathrm{C}_\kappa H}\le\delta$. Then
$\norm{z}{L^\infty(B_1)}\le1$ and
$\norm{\widetilde g}{L^q(B_s)}\le\delta s^\theta$.
Since $Dz(0)=0$ and $\beta\le1+\theta-\frac{n}{q}$,
Lemma~\ref{lem:point-small} applies with $\gamma=\mu=0$ and $M=1$.
Thus
\[
  \sup_{B_s}|z|+s\sup_{B_{\frac{s}{2}}}|Dz|
  \le \mathrm{C}s^{1+\beta}
\]
for every $ 0<s\le1 $. Taking $s=\frac{r}{\tau}$ and returning to $v$ proves \eqref{lemma6.3:eq2} for $0<r\le\tau$. For $\tau<r\le1$, \eqref{lemma6.3:eq2} follows
from the bounds on $v$ in $B_1$ and on $Dv$ in $B_{\frac{1}{2}}$ since $r^{1+\beta}\ge\tau^{1+\beta}$.
\end{proof}

We now combine Lemmas~\ref{lem:point-small} and~\ref{lem:point-noncritical} to prove Theorem~\ref{thm:extra12}.

\begin{proof}[Proof of Theorem~\ref{thm:extra12}]
Fix $B_R(x_0)\Subset B_1$ and recall \hyperref[A4]{\textbf{(A4)}}. Set $K_R:=K R^{1+\theta-\frac{n}{q}}$ and
\[
  A_R:=\frac{\norm{u-u(x_0)}{L^\infty(B_R(x_0))}}{R}
      +K_R^{\frac{1}{1+\gamma}}
      +K_R^{\frac{1}{1+\mu}}.
\]
If $A_R=0$, then $u$ is constant in $B_R(x_0)$ and the conclusion
follows. Assume $A_R>0$. Let $\eta$ and $\delta\in(0,1)$ be the
constants in Lemma~\ref{lem:point-unit} for the given $\beta$.
Choose $T\ge1$ so that
\[
  \frac{BM^2}{T^{1+\gamma}}\le\delta,
\]
and define
\[
  J:=T A_R,
  \quad
  w(y):=\frac{u(x_0+Ry)-u(x_0)}{RJ}.
\]
Then $w(0)=0$, $\norm{w}{L^\infty(B_1)}\le\frac{1}{T}$, and $ w $ solves
\[
  \widehat\Phi(y,|Dw|)\widehat F(D^2w)=\widehat f
  \quad\text{in }B_1,
\]
where
\[
  \begin{aligned}
    \widehat F(\mathrm{X})
      &:=\frac{R}{J}F\!\left(\frac{J}{R}\mathrm{X}\right),\\
    \widehat\Phi(y,t)
      &:=\frac{\Phi(x_0+Ry,Jt)}{\Phi(x_0+Ry,J)},\\
    \widehat f(y)
      &:=\frac{R f(x_0+Ry)}{J\Phi(x_0+Ry,J)}.
  \end{aligned}
\]
It is readily seen that the rescaled operator $ \widehat F$ satisfies \hyperref[A1]{\bf (A1)}, and
$\widehat\Phi$ fulfills \hyperref[A3]{\bf (A3)} with $\widehat\Phi(y,1)=1$.
By \eqref{eq:powerbounds} and the definition of $J$, it infers
\[
  J\Phi(x,J)\ge\frac{1}{BM}\min\{J^{1+\gamma},J^{1+\mu}\},
  \quad
  \min\{J^{1+\gamma},J^{1+\mu}\}\ge T^{1+\gamma}K_R.
\]
Thus using \hyperref[A4]{\textbf{(A4)}}, we have that for every $0<s\le1$,
\begin{equation}\label{eq:normalized-source-decay}
  \norm{\widehat f}{L^q(B_s)}
  \le \frac{BM K_R}{\min\{J^{1+\gamma},J^{1+\mu}\}}s^\theta
  \le \frac{\delta}{M}s^\theta.
\end{equation}

By Theorem~\ref{thm:main}, $w$ is differentiable at the origin.
Write $p=Dw(0)$. For each $s\in(0,1]$, we want to show
\begin{equation}\label{eq:normalized-tangent-estimate}
  \sup_{y\in B_s}|w(y)-p\cdot y|
  +s\sup_{B_{\frac{s}{2}}}|Dw-p|
  \le \mathrm{C}s^{1+\beta}.
\end{equation}

We distinguish three cases as follows.

\medskip
\noindent
{\bf Case 1.}  $|p|\le\eta s^\beta$.
By \eqref{eq:normalized-source-decay}, Lemma~\ref{lem:point-small}
applies at radius $s$ and gives
\[
  \sup_{B_s}|w|+s\sup_{B_{\frac{s}{2}}}|Dw|
  \le \mathrm{C}s^{1+\beta}.
\]
Since $s|p|\le\eta s^{1+\beta}$, the triangle inequality yields
\eqref{eq:normalized-tangent-estimate}.

\medskip
\noindent
{\bf Case 2.} $\eta s^\beta<|p|\le\eta$.
Set
\[
  t:=\left(\frac{|p|}{\eta}\right)^{\frac{1}{\beta}},
  \quad
  v(y):=\frac{w(ty)}{t^{1+\beta}}.
\]
Then $s<t\le1$ and $|p|=\eta t^\beta$. Applying
Lemma~\ref{lem:point-small} to $w$ at radius $t$, we obtain
$\sup_{B_t}|w|\le \mathrm{C}t^{1+\beta}$. Hence
\[
  \norm{v}{L^\infty(B_1)}\le \mathrm{C},
  \qquad
  |Dv(0)|=\frac{|p|}{t^\beta}=\eta.
\]
By \eqref{eq:point-forcing} and \eqref{eq:normalized-source-decay},
the source $f_t$ in the equation for $v$ satisfies
\[
  \norm{f_t}{L^q(B_r)}
  \le \delta\,t^{1+\theta-\frac{n}{q}-(1+\mu)\beta}r^\theta
  \le r^\theta,
  \quad 0<r\le1,
\]
where the last inequality follows from
$(1+\mu)\beta\le1+\theta-\frac{n}{q}$. Since $\mu\ge0$, this
also gives $\beta\le1+\theta-\frac{n}{q}$.
Lemma~\ref{lem:point-noncritical} therefore applies to $v$ with
$\kappa=\eta$. Taking the radius $\frac{s}{t}$ and multiplying
the resulting estimate by $t^{1+\beta}$ gives
\eqref{eq:normalized-tangent-estimate}.

\medskip
\noindent
{\bf Case 3.} $|p|>\eta$.
In this case \eqref{eq:normalized-source-decay} allows us to apply
Lemma~\ref{lem:point-noncritical} directly to $w$ with $\kappa=\eta$.
This proves \eqref{eq:normalized-tangent-estimate}.

\medskip
Finally, let $\ell_{x_0}(x):=u(x_0)+Du(x_0)\cdot(x-x_0)$.
Since $Du(x_0)=Jp$, we obtain
\[
  u(x_0+Ry)-\ell_{x_0}(x_0+Ry)=RJ\bigl(w(y)-p\cdot y\bigr),
  \quad
  Du(x_0+Ry)-Du(x_0)=J\bigl(Dw(y)-p\bigr).
\]
For $0<r\le\frac{R}{4}$, apply \eqref{eq:normalized-tangent-estimate}
with $s=\frac{r}{R}$ to the function and with $s=\frac{2r}{R}$
to its gradient. Recalling that $J=T A_R$, we conclude that
\[
  \sup_{B_r(x_0)}|u-\ell_{x_0}|
  +r\sup_{B_r(x_0)}|Du-Du(x_0)|
  \le \mathrm{C} R A_R\left(\frac{r}{R}\right)^{1+\beta}.
\]

This finish the proof of Theorem~\ref{thm:extra12}.
\end{proof}

\subsection{Pointwise $ C^{2,\epsilon}$ regularity at a local extremum}\label{Section6.2}
In this subsection, we first establish a decay estimate for nonnegative solutions
that vanish at the origin. We then use the $L^q$ decay of the source
to estimate how fast $u-u(x_0)$ and $Du$ vanish at a local extremum
$x_0$. Finally, we show that $D^2u(x_0)=0$ whenever
$\theta>\mu+\frac{n}{q}$, completing the proof of
Theorem~\ref{thm:extra13}.

\begin{lemma}\label{lem:extremum-decay}
Let $n<q<\infty$. Suppose that $F$ and $\Phi$ satisfy
\hyperref[A1]{\textbf{(A1)}}--\hyperref[A3]{\textbf{(A3)}}
with $0\le\gamma\le\mu$ and $\Phi(x,1)=1$ for every $x\in B_1$.
For each $k>0$, there exists
$\delta=\delta(n,\lambda,\Lambda,q,\gamma,\mu,M,k)\in(0,1)$
such that the following holds.

Let $v\in C(B_1)$ be an $L^q$-viscosity solution of
\[
  \Phi(x,|Dv|)F(D^2v)=g \quad\text{in }B_1,
\]
where $g\in L^q(B_1)$. If $0\le v\le1$ in $B_1$, $v(0)=0$,
and $\norm{g}{L^q(B_1)}\le\delta$, then
\[
  \sup_{B_{\frac{1}{2}}}v\le 2^{-k}.
\]
\end{lemma}

\begin{proof}
Suppose the conclusion fails for some $k>0$, then there exist
operators $F_j$ and coefficients $\Phi_j$ satisfying the hypotheses
with the same constants, and $L^q$-viscosity solutions $v_j$ of
\[
  \Phi_j(x,|Dv_j|)F_j(D^2v_j)=g_j \quad\text{in }B_1,
\]
such that $0\le v_j\le1$ in $B_1$, $v_j(0)=0$, and $ ||g_j||_{L^q(B_1)} \to0 $, however,
\begin{equation}\label{Lemma6.4:eq1}
  \sup_{B_{\frac{1}{2}}}v_j>2^{-k}.
\end{equation}

By Proposition~\ref{prop:stability}, a subsequence converges locally
uniformly in $B_1$ to a viscosity solution $h$ of
\[
  F_\infty(D^2h)=0 \quad\text{in }B_1,
\]
where $F_\infty$ is uniformly elliptic and $F_\infty(0)=0$.
Since $h\ge0$ and $h(0)=0$, the interior Harnack inequality
\cite{CC95} gives
\[
  \sup_{B_{\frac{1}{2}}}h
  \le \mathrm{C}\inf_{B_{\frac{1}{2}}}h=0.
\]
Thus $\sup_{B_{\frac{1}{2}}}v_j\to0$ by uniform convergence on
$\overline{B_{\frac{1}{2}}}$, contradicting \eqref{Lemma6.4:eq1}.
\end{proof}

Now we commence with the proof of Theorem~\ref{thm:extra13}.

\begin{proof}[Proof of Theorem~\ref{thm:extra13}]
It suffices to consider a local minimum. At a local maximum, we apply
the same argument to $-u$, with operator $\mathrm{X}\mapsto-F(-\mathrm{X})$ and source
$-f$. Choose $B_R(x_0)\Subset B_1$ so that $u\ge u(x_0)$ in
$B_R(x_0)$. For simplicity, set
\[
  \varepsilon:=\frac{\theta-\mu-\frac{n}{q}}{1+\mu}>0,
  \quad k:=2+\varepsilon.
\]
Then $(k-1)(1+\mu)=1+\theta-\frac{n}{q}$.

\medskip
\noindent
{\bf Step 1.} Let $\delta$ be the constant in Lemma~\ref{lem:extremum-decay}
corresponding to $k$. With $K_R:=K R^{1+\theta-\frac{n}{q}}$, set
\[
  J:=\frac{\norm{u-u(x_0)}{L^\infty(B_R(x_0))}}{R}
    +\left(\frac{BM K_R}{\delta}\right)^{\frac{1}{1+\gamma}}
    +\left(\frac{BM K_R}{\delta}\right)^{\frac{1}{1+\mu}}.
\]
If $J=0$, then $u$ is constant in $B_R(x_0)$ and the conclusion
follows. Assume $J>0$. For $0<r\le R$, define
\[
  a_r:=J\left(\frac{r}{R}\right)^{k-1},
  \quad
  v_r(y):=\frac{u(x_0+ry)-u(x_0)}{r a_r}.
\]
Then $v_r\ge0$, $v_r(0)=0$, and $ v_r $ satisfies
\[
  \Phi_r(y,|Dv_r|)F_r(D^2v_r)=f_r
  \quad\text{in }B_1,
\]
where
\[
  \begin{aligned}
    F_r(\mathrm{X})
      &:=\frac{r}{a_r}F\!\left(\frac{a_r}{r}\mathrm{X}\right),\\
    \Phi_r(y,t)
      &:=\frac{\Phi(x_0+ry,a_r t)}{\Phi(x_0+ry,a_r)},\\
    f_r(y)
      &:=\frac{r f(x_0+ry)}{a_r\Phi(x_0+ry,a_r)}.
  \end{aligned}
\]
It is straightforward to see that $F_r$ have the same ellipticity constants as $F$ and $\Phi_r$ satisfy the same growth condition as $\Phi$. Moreover, $\Phi_r(y,1)=1$ for every $y\in B_1$.

Since $r\le R$ and $\gamma\le\mu$, \eqref{eq:powerbounds} gives
\[
  a_r\Phi(x,a_r)
  \ge \frac{\min\{a_r^{1+\gamma},a_r^{1+\mu}\}}{BM}
  \ge \frac{\min\{J^{1+\gamma},J^{1+\mu}\}}{BM}
      \left(\frac{r}{R}\right)^{(k-1)(1+\mu)}.
\]
Changing variables and using \hyperref[A4]{\textbf{(A4)}}, we obtain
\[
  \norm{f_r}{L^q(B_1)}
  \le \frac{BM K_R}{\min\{J^{1+\gamma},J^{1+\mu}\}}
      \left(\frac{r}{R}\right)^{
        1+\theta-\frac{n}{q}-(k-1)(1+\mu)}.
\]
The exponent of $\frac{r}{R}$ is $ 0 $ by the choice of $k$.
Hence the definition of $J$ yields
\[
  \norm{f_r}{L^q(B_1)}\le\delta
\]
for every $ 0<r\le R $.

\medskip
\noindent
{\bf Step 2.}
Let $r_j=2^{-j}R$ for $j\ge0$. By construction, $0\le v_R\le1$
in $B_1$. Suppose that $v_{r_j}\le1$ in $B_1$.
Lemma~\ref{lem:extremum-decay} gives
$\sup_{B_{\frac{1}{2}}}v_{r_j}\le2^{-k}$. Since
\[
  v_{r_{j+1}}(y):=2^k v_{r_j}\!\left(\frac{y}{2}\right),
\]
we also have $v_{r_{j+1}}\le1$ in $B_1$. Thus, by induction,
$0\le v_{r_j}\le1$ in $B_1$ for every $j$. Theorem~\ref{thm:main}
now gives the uniform gradient bound
\[
  \sup_{B_{\frac{1}{2}}}|Dv_{r_j}|\le \mathrm{C},
  \quad j\ge0.
\]
For $0<r\le\frac{R}{4}$, choose $j$ so that $2r\le r_j<4r$.
Scaling back to $B_r(x_0)$, we find
\[
  \sup_{B_r(x_0)}|u-u(x_0)|\le r_j a_{r_j},
  \quad
  \sup_{B_r(x_0)}|Du|\le \mathrm{C} a_{r_j}.
\]
Substituting $a_{r_j}:=J(\frac{r_j}{R})^{k-1}$ yields
\begin{equation}\label{eq:extremum-decay-proof}
  \sup_{B_r(x_0)}|u-u(x_0)|
  +r\sup_{B_r(x_0)}|Du|
  \le \mathrm{C} R J\left(\frac{r}{R}\right)^{2+\varepsilon}.
\end{equation}
By the definition of $J$, we get
\[
  J\le \mathrm{C}\left(
    \frac{\norm{u-u(x_0)}{L^\infty(B_R(x_0))}}{R}
    +K_R^{\frac{1}{1+\gamma}}+K_R^{\frac{1}{1+\mu}}
  \right).
\]

\medskip
\noindent
{\bf Step 3.}
Theorem~\ref{thm:main} gives differentiability of $u$ at $x_0$.
Since $x_0$ is a local minimum, $Du(x_0)=0$. For
$0<|h|\le\frac{R}{8}$, take $r=2|h|$ in
\eqref{eq:extremum-decay-proof}. The gradient estimate gives
\[
  \frac{|Du(x_0+h)-Du(x_0)|}{|h|}
  \le \frac{\mathrm{C}J}{R}\left(\frac{|h|}{R}\right)^\varepsilon
  \longrightarrow 0
  \qquad\text{as }h\to0.
\]
Hence $Du$ is differentiable at $x_0$ and $D^2u(x_0)=0$.
The desired pointwise $ C^{2,\epsilon}$ estimate \eqref{eq:center-extreme} follows from \eqref{eq:extremum-decay-proof}.
\end{proof}

\vspace{2mm}

\subsection{Sharpness}
It suffices to consider the power model $|Du|^\mu\Delta u=f$,
with $\mu\ge0$, at the origin.

\begin{enumerate}[label=\textup{(\arabic*)},leftmargin=*]

\item \emph{The data exponents in Theorems~\ref{thm:extra12}
and~\ref{thm:extra13}.}
For $\theta>0$, set
\[
  b:=\frac{1+\theta-\frac{n}{q}}{1+\mu},
  \quad u(x):=|x|^{1+b}.
\]
For $x\ne0$, direct differentiation gives
$|Du|^\mu\Delta u=\mathrm{C}_{1}|x|^{\theta-\frac{n}{q}}$ with $\mathrm{C}_{1}>0$.
Thus $\norm{f}{L^q(B_r)}=\mathrm{C}_{2}r^\theta$. At the origin, we have $Du(0)=0$, and
\[
  \sup_{B_r}|u-u(0)|=r^{1+b},
  \quad
  \sup_{B_r}|Du-Du(0)|=(1+b)r^b.
\]
Hence the exponent $b$ in Theorem~\ref{thm:extra12} cannot be
increased when the data determine the regularity. At $\theta=0$,
the same conclusion follows by taking $u(x)=|x|^{1+s}$ with
$s>\frac{1-\frac{n}{q}}{1+\mu}$ arbitrarily close to this threshold,
so that $f\in L^q(B_1)$.

\vspace{2mm}
If $\theta>\mu+\frac{n}{q}$, the original example has a minimum
at the origin and $1+b=2+\varepsilon$. Therefore it also attains the order of vanishing in Theorem~\ref{thm:extra13}.

\vspace{3mm}

\item \emph{The strict inequality in Theorem~\ref{thm:extra13}.}
Take $u(x)=|x|^2$, then $f(x)=2^{1+\mu}n|x|^\mu$, and
\[
  \norm{f}{L^q(B_r)}=\mathrm{C} r^{\mu+\frac{n}{q}}.
\]
Thus \hyperref[A4]{\textbf{(A4)}} holds with
$\theta=\mu+\frac{n}{q}$. One can directly verify that $u$ attains its minimum at the
origin with $D^2u(0)=2\mathrm{I}$. Hence equality in the hypothesis
$\theta>\mu+\frac{n}{q}$ does not suffice for the Hessian to vanish.

\vspace{3mm}

\item \emph{The local extremum assumption.}
For $n\ge2$, the harmonic polynomial $u(x)=x_1^2-x_2^2$ has
$f\equiv0$. The origin is a critical point, but
$\partial_{11}u(0)=2$. Thus the condition $Du(0)=0$ alone
cannot replace the local extremum assumption.
\end{enumerate}

\end{document}